\documentclass[11pt,a4paper]{article}

\usepackage[T1]{fontenc}
\usepackage[utf8]{inputenc}
\usepackage{mathptmx}
\usepackage[scaled=0.9]{helvet}
\usepackage{courier}
\usepackage[margin=2.7cm]{geometry}
\usepackage{amsmath,amssymb,amsthm,mathtools}
\usepackage{enumitem}
\usepackage{booktabs}
\usepackage{algorithm}
\usepackage{algpseudocode}
\usepackage{tikz}
\usepackage{microtype}

\usepackage[colorlinks=true,linkcolor=blue!50!black,citecolor=blue!50!black,urlcolor=blue!50!black]{hyperref}

\numberwithin{equation}{section}

\theoremstyle{plain}
\newtheorem{theorem}{Theorem}[section]
\newtheorem{lemma}[theorem]{Lemma}
\newtheorem{proposition}[theorem]{Proposition}
\newtheorem{corollary}[theorem]{Corollary}
\newtheorem{conjecture}[theorem]{Conjecture}
\theoremstyle{definition}
\newtheorem{example}[theorem]{Example}
\newtheorem{problem}[theorem]{Problem}
\theoremstyle{remark}
\newtheorem{remark}[theorem]{Remark}

\newcommand{\R}{\mathbb{R}}

\newcommand{\Z}{\mathbb{Z}}
\newcommand{\T}{\mathsf{T}}
\newcommand{\In}{\operatorname{In}}
\newcommand{\ip}{i_{+}}
\newcommand{\iz}{i_{0}}
\newcommand{\im}{i_{-}}
\newcommand{\diag}{\operatorname{diag}}

\title{The inertia of the distance matrix of threshold graphs}

\author{Dionatan R.\ Schmidt\thanks{Universidade Federal do Pampa (UNIPAMPA), Campus Alegrete,
Alegrete, RS, Brazil. E-mail: \texttt{dionatanschmidt@unipampa.edu.br
}. ORCID: 0009-0006-1453-6860.}
\and
Fernando C.\ Tura\thanks{Departamento de Matem\'atica, Universidade Federal de Santa Maria (UFSM),
97105-900 Santa Maria, RS, Brazil. E-mail: \texttt{fernando.tura@ufsm.br}.}}

\date{}

\begin{document}
\maketitle

\begin{abstract}
Let $G$ be a connected threshold graph with creation sequence
$0^{t_1}1^{s_1}\cdots0^{t_h}1^{s_h}$, and let $D$ be its distance matrix. We prove that the number
of positive eigenvalues of $D$ is at least $\lfloor(h+\tfrac32)\theta/\pi+\tfrac12\rfloor$, where
$\theta=\arccos(3/4)$, and at most $h+1$; thus, in contrast with trees, it grows linearly with $h$.
Both bounds are sharp for every $h$: the lower bound is the number of positive distance eigenvalues
of the antiregular graph, whose inertia we determine, and the upper bound is attained exactly when
the tridiagonal matrix with diagonal $(t_1-2,s_1,t_2,s_2,\dots,t_h,s_h-2)$ and off-diagonal entries
$\sqrt2$ is positive definite. We also show that, if $t_1\ge2$, the $(h+1)$-th largest eigenvalue
of $D$ lies in the interval $(-1,\min\{t_1-2,\,s_h/2-1\})$. The proofs rest on an explicit
congruence between $D-\lambda I$ and the direct sum of a scalar matrix and a symmetric tridiagonal
matrix of order $2h$ whose entries are linear in $\lambda$. This reduction also gives a short proof
of the description of the distance spectrum due to Lu, Huang and Lou, an interpretation in terms of
inertia of a tridiagonal matrix of Alazemi, An\dj eli\'c, Koledin and Stani\'c, and an algorithm
that computes the inertia of $D-\lambda I$ with $O(h)$ arithmetic operations.
\end{abstract}



\section{Introduction}\label{sec:intro}

How many positive eigenvalues can the distance matrix of a graph have? The question goes back to
Graham and Pollak~\cite{GP71}, who proved, in their work on an addressing problem for loop
switching, that the distance matrix of a tree on $n$ vertices has exactly one positive and $n-1$
negative eigenvalues, whatever the tree. The inertia of distance matrices has since been determined
for several other classes of graphs; see~\cite{ZG13,LLL15} and the survey~\cite{AH14}. In this
paper we answer the question for threshold graphs. In contrast with trees, the number of positive
eigenvalues is not bounded: it grows linearly with a parameter of the graph that we call its number
of levels, and we determine its exact range.

Let $G$ be a connected graph with vertices $v_1,\dots,v_n$. Its \emph{distance matrix} $D=D(G)$
has the distance $d(v_p,v_q)$ in position $(p,q)$, and the eigenvalues $\mu_1\ge\dots\ge\mu_n$ of
$D$ are the \emph{distance eigenvalues} of $G$. The \emph{inertia} of a symmetric matrix $M$ is the
triple $\In(M)=(\ip(M),\iz(M),\im(M))$ of the numbers of its positive, zero and negative
eigenvalues, counted with multiplicity. Thus $\In(D-\lambda I)$ records how many distance
eigenvalues are larger than, equal to, and smaller than $\lambda$, and $\ip(D)$ is the number of
positive ones.

A \emph{threshold graph}~\cite{CH77,MP95} is a graph that can be built from a single vertex by
repeatedly adding either an isolated vertex or a dominating vertex. The construction is recorded by
the \emph{creation sequence} $b=(b_1,\dots,b_n)$, where $b_k=1$ if the $k$-th vertex is added as a
dominating vertex and $b_k=0$ otherwise, with $b_1=0$ by convention. The graph is connected if and
only if $b_n=1$, and then
\begin{equation}\label{eq:signature}
b = 0^{t_1}1^{s_1}\,0^{t_2}1^{s_2}\cdots 0^{t_h}1^{s_h},\qquad t_i,s_i\ge 1,
\end{equation}
for a unique $h\ge 1$ and unique positive integers $t_i,s_i$. We call $(t_1,s_1,\dots,t_h,s_h)$ the
\emph{signature} of $G$ and $h$ its number of \emph{levels}, and we write $t=\sum_i t_i$ and
$s=\sum_i s_i$, so that $n=t+s$. A connected threshold graph has diameter at most two, so its
distance matrix is $D=2(J-I)-A$, where $A$ is the adjacency matrix and $J$ is the all-ones matrix.
Among the threshold graphs with $h$ levels, the one with the fewest vertices is the
\emph{antiregular graph} $A_{2h}=G\bigl((01)^h\bigr)$, in which every run has length one.

The position of the distance eigenvalues of a threshold graph relative to $-1$ and $-2$ is well
understood. We collect what is known in a single statement.

\begin{theorem}[Lu, Huang and Lou~\cite{LHL18}; Dratman et al.~\cite{DGMP22}]\label{thm:known}
Let $G$ be a connected threshold graph with signature $(t_1,s_1,\dots,t_h,s_h)$, and let
$\varepsilon=1$ if $t_1=1$ and $\varepsilon=0$ if $t_1\ge2$.
\begin{enumerate}[label=\textup{(\alph*)},leftmargin=2.2em]
\item The number $-2$ is a distance eigenvalue of multiplicity $t-h$, and $-1$ is a distance
eigenvalue of multiplicity $s-h+\varepsilon$; a multiplicity $0$ means that the number is not an
eigenvalue.
\item Exactly $h+1-\varepsilon$ distance eigenvalues are larger than $-1$, exactly $h-1$ are
smaller than $-2$, and none lies in $(-2,-1)$.
\item Every distance eigenvalue other than $-1$ and $-2$ is simple; in particular $\iz(D)\le1$.
\hfill$\square$
\end{enumerate}
\end{theorem}

Parts (a) and~(b) and the simplicity in~(c) are~\cite[Theorem~3.1 and Corollary~3.4]{LHL18}, where
the roles of $s$ and $t$ are interchanged; the bound $\iz(D)\le1$ is due to Dratman, Grippo,
Moyano and Pastine~\cite{DGMP22}. In addition, Alazemi, An\dj eli\'c, Koledin and
Stani\'c~\cite{AAKS21} showed that no distance eigenvalue other than $-2$ lies in the interval
$\bigl(\tfrac{-3-\sqrt2}{2},-1\bigr)$ and computed $\det D$, and Lazzarin, M\'arquez and
Tura~\cite{LMT23} gave an explicit formula for the characteristic polynomial of $D$.

Theorem~\ref{thm:known} tells us how many distance eigenvalues exceed $-1$, but not how many of
them are positive. Since $D$ has zero trace, it has at least one positive eigenvalue, and by
Theorem~\ref{thm:known}(b) it has at most $h+1$. We are not aware of any result between these two
bounds. The theorem of Graham and Pollak might suggest that $\ip(D)$ stays small, whereas
Theorem~\ref{thm:known} allows it to be as large as $h+1$.

\subsection{Main results}

Our main result determines the range of $\ip(D)$ for each number of levels. For $h\ge1$ let
\begin{equation}\label{eq:ah}
a(h)=\Bigl\lfloor\frac{(2h+3)\,\theta}{2\pi}+\frac12\Bigr\rfloor,\qquad
\theta=\arccos\frac34,\qquad \frac{\theta}{\pi}=0.23005\ldots,
\end{equation}
so that $a(h)$ is the integer nearest to $(h+\tfrac32)\,\theta/\pi$; for instance, $a(h)=1$ for
$h\le5$, $a(6)=2$ and $a(100)=23$. Given a signature $(t_1,s_1,\dots,t_h,s_h)$, let $S_0$ be the
symmetric tridiagonal matrix of order $2h$ with diagonal
$(t_1-2,\,s_1,\,t_2,\,s_2,\,\dots,\,t_h,\,s_h-2)$ and all off-diagonal entries equal to $\sqrt2$;
for $h=1$ its diagonal is $(t_1-2,\,s_1-2)$.

\begin{theorem}\label{thm:main}
Let $h\ge1$.
\begin{enumerate}[label=\textup{(\alph*)},leftmargin=2.2em]
\item The distance matrix of the antiregular graph $A_{2h}$ is nonsingular and has exactly $a(h)$
positive eigenvalues.
\item Every connected threshold graph $G$ with $h$ levels satisfies
\[
a(h)\ \le\ \ip\bigl(D(G)\bigr)\ \le\ h+1 .
\]
\item Equality $\ip(D(G))=h+1$ holds if and only if $S_0$ is positive definite. In particular it
holds if $t_1\ge4$, $s_h\ge4$ and all other entries of the signature are at least $3$.
\end{enumerate}
\end{theorem}

Both bounds in~(b) are sharp for every $h$: the lower one is attained by $A_{2h}$, by~(a), and the
upper one by $G\bigl((0^41^4)^h\bigr)$, by~(c). The upper bound itself is contained in
Theorem~\ref{thm:known}(b); what~(c) adds is a description of the graphs that attain it. The lower
bound gives $\ip(D)>0.23\,h-0.16$, so the number of positive distance eigenvalues of a threshold
graph grows linearly with its number of levels. In particular, a connected threshold graph that
has a single positive distance eigenvalue, as every tree does, has at most five levels, and
$A_{10}$ is the only such graph with five levels (Corollary~\ref{cor:one}). The antiregular graph
is not the only graph that attains the lower bound: Example~\ref{ex:running} exhibits a graph on
six vertices with $h=2$ and $\ip(D)=1=a(2)$.

Our second result concerns the eigenvalue $\mu_{h+1}$, which by Theorem~\ref{thm:known} is the
smallest distance eigenvalue larger than $-1$ when $t_1\ge2$. We show in Theorem~\ref{thm:mu}
that in this case
\[
-1\ <\ \mu_{h+1}\ <\ \min\{\,t_1-2,\ s_h/2-1\,\},
\]
and that neither upper bound can be improved. Consequently, $D$ has an eigenvalue in
$(-1,-\tfrac12)$ whenever $t_1\ge2$ and $s_h=1$, and in particular whenever $-1$ is not a distance
eigenvalue (Corollary~\ref{cor:half}). This complements the eigenvalue-free intervals
of~\cite{LHL18,AAKS21}, and it allows us to describe the bounded intervals that contain no distance
eigenvalue of at least one connected threshold graph (Corollary~\ref{cor:intervals}).

\subsection{Method: the reduced pencil}\label{sec:idea}

Two elementary features of threshold graphs are behind all the proofs. The vertices of a run
of~\eqref{eq:signature} are \emph{twins}: they have the same distance to every other vertex. And
the distance between two distinct vertices depends only on the vertex created later: it is $1$ if
that vertex is dominating and $2$ otherwise. The first feature splits off the eigenvalues $-1$ and
$-2$; the second makes what remains tridiagonal after taking consecutive differences. Together
they give, for every $\lambda\in\R$, the congruence
\[
D-\lambda I\ \cong\ \bigl(-(\lambda+2)\,I_{t-h}\bigr)\oplus\bigl(-(\lambda+1)\,I_{s-h}\bigr)\oplus
T(\lambda),\qquad T(\lambda)=\Sigma-E\,\Gamma(\lambda)\,E^{\T},
\]
of Theorem~\ref{thm:reduction}, where $\Sigma$ is a diagonal matrix of signs, $E$ is bidiagonal,
and $\Gamma(\lambda)$ is the diagonal matrix with entries $(\lambda+2)/t_i$ and $(\lambda+1)/s_i$.
We call $T(\lambda)$ the \emph{reduced pencil}. It is symmetric, tridiagonal, of order $2h$, and
linear in $\lambda$.

Neither ingredient is new. The passage to the quotient by classes of twins is the starting point
of~\cite{LHL18,AAKS21,LMT23,DGMP22}, and the congruence by consecutive differences was used by
Bapat~\cite{Bapat13} to compute the inertia of the adjacency matrix of a threshold graph. What we
add is that the two combine into a single congruence, valid for all $\lambda$ at once, whose
outcome is explicit. The tridiagonal matrices attached to $D$ in~\cite{LMT23,AAKS21,DGMP22} were
obtained by row operations, which preserve determinants and ranks but not inertia. The
diagonalization algorithms of~\cite{JTT13b,Du18} do proceed by congruence and compute the inertia
of any given graph, but they work vertex by vertex and for one value of $\lambda$ at a time, and
so they do not lead to formulas in terms of $h$.

Theorem~\ref{thm:main} is derived from the reduced pencil as follows. The upper bound in~(b) is
part of Theorem~\ref{thm:known}, and the lower bound follows from~(a) by Cauchy interlacing,
because $D(A_{2h})$ is a principal submatrix of the distance matrix of every threshold graph with
$h$ levels (Lemma~\ref{lem:monotone}). It therefore suffices to prove (a) and~(c). For this we show,
by a Schur complement argument, that $\ip(D)=\ip(S_0)-(h-1)$. This is a special case of an inertia
identity between $T(\lambda)$ and the tridiagonal matrix $S_x$ that Alazemi et
al.~\cite{AAKS21} derived from the quotient matrix (Theorem~\ref{thm:dual}); the identity shows
that, for $x$ outside $[-2,-1]$, the matrix $S_x$ carries not only the characteristic polynomial
but also the inertia of $D-xI$. Part~(c) follows at once. For $A_{2h}$, the matrix $S_0$ is
$I+\sqrt2\,A(P_{2h})$ with its two corner entries decreased by $2$, where $A(P_{2h})$ is the
adjacency matrix of the path on $2h$ vertices. Its leading principal minors of order less than $2h$
satisfy the recurrence $q_k=q_{k-1}-2q_{k-2}$, whose characteristic roots are
$\sqrt2\,e^{\pm i\psi}$ with $\cos\psi=1/(2\sqrt2)$, and counting the sign changes of the minors
gives $a(h)$. The angle $\theta$ enters as $\pi-2\psi$, and the irrationality of $\theta/\pi$
ensures that no minor vanishes.

The reduced pencil has three further consequences. Since the inertia of a tridiagonal matrix is
read off from its pivots, Algorithm~\ref{alg:inertia} computes $\In(D-\lambda I)$, and hence the
number of distance eigenvalues in any interval, with $O(h)$ arithmetic operations, whatever the
sizes of the parts $t_i$ and $s_i$ (Theorem~\ref{thm:algorithm}); the algorithms
of~\cite{JTT13b,Du18} perform one step per vertex. At $\lambda=-1$ and $\lambda=-2$ the pencil
splits into blocks of order at most two, which gives a short proof of Theorem~\ref{thm:known}
(Section~\ref{sec:layout}). And since reversing the signature merely reverses $S_0$, the inertia
of $D$ is invariant under this operation, although the spectrum is not
(Corollary~\ref{cor:reversal}).

\subsection{Related work and organization}

For the adjacency matrix of a threshold graph, Jacobs, Trevisan and Tura~\cite{JTT13a} gave an
$O(n)$ algorithm that produces a diagonal matrix congruent to $A+xI$, and Bapat~\cite{Bapat13}
determined the inertia of $A$ from the creation sequence; see also~\cite{ADFS20}. For the distance
matrix, an $O(n)$ diagonalization algorithm was announced in~\cite{JTT13b} and extended to cographs
by Du~\cite{Du18}, and Lou and Lin~\cite{LL21} extended part of~\cite{LHL18} to cographs. Jana,
Mahato and Sivasubramanian~\cite{JMS25} considered the matrices obtained from $D$ by replacing its
entries $0$, $1$ and $2$ by three real parameters, and obtained eigenvalue-free intervals for two
cones of such matrices; our reduction applies to this whole family (Remark~\ref{rem:other}). We
refer to~\cite{HJT22} and to the survey~\cite{MMT26} for more background.

The antiregular graph is the unique connected graph on $2h$ vertices with exactly two vertices of
the same degree~\cite{Mer03}. Its adjacency spectrum was described in~\cite{Mun09,ALPS18}, and
Ghorbani~\cite{Gho19} obtained an eigenvalue-free interval for the adjacency matrix of threshold
graphs. Aguilar, Ficarra, Schurman and Sullivan~\cite{AFSS20} used the fact that every threshold
graph contains a large antiregular induced subgraph, together with interlacing, to locate adjacency
eigenvalues of threshold graphs; Lemma~\ref{lem:monotone} is the distance analogue of their
argument.

The paper is organized as follows. Section~\ref{sec:prelim} fixes notation, displays the distance
matrix in block form and works out a small example. Section~\ref{sec:pencil} proves the reduction,
and Section~\ref{sec:algorithm} presents the algorithm. Section~\ref{sec:layout} contains the short
proof of Theorem~\ref{thm:known}. Section~\ref{sec:dual} establishes the inertia identity with
$S_\lambda$ and proves Theorem~\ref{thm:main}(c) and the results on $\mu_{h+1}$, and
Section~\ref{sec:positive} proves Theorem~\ref{thm:main}(a) and~(b). Section~\ref{sec:final}
discusses the limits of the method and states open problems. All statements that can be decided by
a finite computation were also checked by computer (Remark~\ref{rem:computer}); these computations
are not used in the proofs.

\section{Preliminaries}\label{sec:prelim}

\subsection{Notation}

Throughout the paper, $G$ is a connected threshold graph on $n\ge 2$ vertices with creation
sequence~\eqref{eq:signature}, and $v_1,\dots,v_n$ are its vertices in the order of creation. All
matrices are real. Table~\ref{tab:notation} collects the symbols that are used in more than one
section.

\begin{table}[ht]
\centering
\small
\begin{tabular}{@{}lll@{}}
\toprule
Symbol & Meaning & Defined in\\
\midrule
$(t_1,s_1,\dots,t_h,s_h)$ & signature; $h$ is the number of levels & \eqref{eq:signature}\\
$t,\ s,\ n$ & $t=\sum t_i$, $s=\sum s_i$, $n=t+s$ & Section~\ref{sec:intro}\\
$\varepsilon$ & $1$ if $t_1=1$ and $0$ otherwise & Theorem~\ref{thm:known}\\
$\mu_1\ge\dots\ge\mu_n$ & distance eigenvalues & Section~\ref{sec:intro}\\
$\In(M)=(\ip,\iz,\im)$, $\iota(x)$ & inertia of $M$, inertia of $[x]$ & Section~\ref{sec:tools}\\
$\mathcal J(a;b)$ & symmetric tridiagonal matrix & Section~\ref{sec:tools}\\
$U_i,\ V_i,\ X_k$ & cells; $X_{2i-1}=U_i$, $X_{2i}=V_i$ & Section~\ref{sec:structure}\\
$m_k,\ c_k$ & $m_k=|X_k|$; $c_k=2$ for odd $k$, $c_k=1$ for even $k$ & Section~\ref{sec:structure}\\
$\gamma_k(\lambda),\ \Gamma(\lambda)$ & $\gamma_k(\lambda)=(\lambda+c_k)/m_k$, $\Gamma=\diag(\gamma_k)$ & \eqref{eq:gamma}\\
$\Sigma,\ E$ & signs $(1,-1,\dots,1,-1,1,1)$; bidiagonal difference matrix & Section~\ref{sec:pencil}\\
$T(\lambda)$ & reduced pencil $\Sigma-E\,\Gamma(\lambda)E^{\T}$ & \eqref{eq:T}\\
$S_\lambda$, $\omega(\lambda)$ & dual matrix; $\omega(\lambda)=\sqrt{(\lambda+1)(\lambda+2)}$ & \eqref{eq:S}\\
$A_{2h}$, $a(h)$, $\theta$ & antiregular graph; $a(h)$ and $\theta=\arccos\frac34$ & \eqref{eq:ah}\\
$G_0$ & the graph $G(0^2\,1\,0\,1^2)$ & Example~\ref{ex:running}\\
\bottomrule
\end{tabular}
\caption{Notation used in more than one section.}
\label{tab:notation}
\end{table}

\subsection{The structure of threshold graphs}\label{sec:structure}

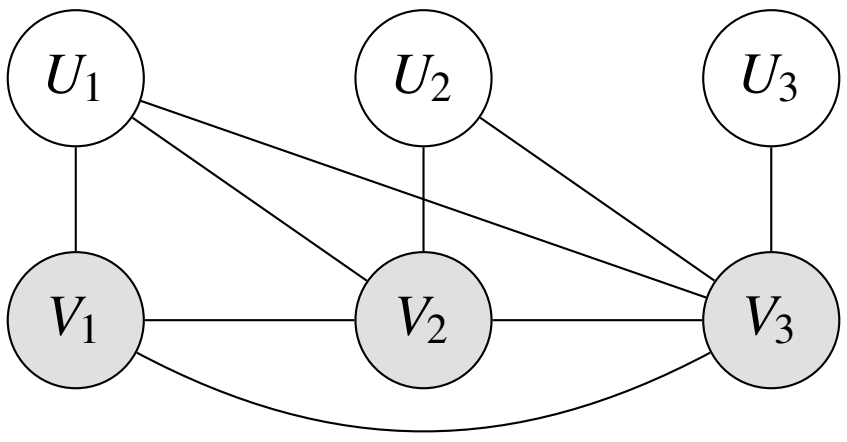
\begin{figure}[ht]
\centering
\begin{tikzpicture}[x=2.3cm,y=1.6cm,
  cellU/.style={draw,circle,minimum size=9mm,inner sep=0pt},
  cellV/.style={draw,circle,minimum size=9mm,inner sep=0pt,fill=black!12}]
\foreach \i in {1,2,3} {
  \node[cellU] (U\i) at (\i,1) {$U_{\i}$};
  \node[cellV] (V\i) at (\i,0) {$V_{\i}$};
}
\foreach \i/\j in {1/1,1/2,1/3,2/2,2/3,3/3} { \draw (U\i) -- (V\j); }
\draw (V1) -- (V2) -- (V3);
\draw (V1) to[bend right=28] (V3);
\end{tikzpicture}
\caption{The cells of a threshold graph with $h=3$ levels. Each $U_i$ is an independent set of
$t_i$ vertices and each $V_i$ (shaded) is a clique of $s_i$ vertices; a line between two cells
means that every vertex of one cell is adjacent to every vertex of the other.}
\label{fig:cells}
\end{figure}

By construction, for $p<q$ the vertices $v_p$ and $v_q$ are adjacent if and only if $b_q=1$. For
$1\le i\le h$, let $U_i$ be the set of the $t_i$ vertices that correspond to the $i$-th run of zeros
in~\eqref{eq:signature}, and let $V_i$ be the set of the $s_i$ vertices that correspond to the
$i$-th run of ones. We call $U_1,V_1,\dots,U_h,V_h$ the \emph{cells} of $G$ and always list them in
this order: the cell $X_k$ is $U_i$ if $k=2i-1$ and $V_i$ if $k=2i$. The adjacency rule shows that
the union of all $U_i$ is an independent set, that the union of all $V_i$ is a clique, and that a
vertex of $U_i$ is adjacent to a vertex of $V_j$ if and only if $i\le j$; see
Figure~\ref{fig:cells}.

Since $b_n=1$, the vertex $v_n$ is adjacent to all other vertices, so $G$ has diameter at most two
and
\begin{equation}\label{eq:dist}
d(v_p,v_q)=2-b_{\max\{p,q\}}\quad (p\ne q),\qquad\text{that is,}\qquad D=2(J-I)-A .
\end{equation}
In words, the distance between two distinct vertices depends only on the vertex created later: it
is $2$ if that vertex lies in some $U_i$ and $1$ if it lies in some $V_i$. With $c_k=2$ for odd
$k$ and $c_k=1$ for even $k$, the block of $D$ in the rows of $X_k$ and the columns of $X_l$ is
therefore $c_{\max\{k,l\}}J$ if $k\ne l$ and $c_k(J-I)$ if $k=l$. For $h=2$, with the cells in the
order $U_1,V_1,U_2,V_2$ and $J$, $I$ of the appropriate sizes,
\begin{equation}\label{eq:block}
D=\begin{pmatrix}
2(J-I) & J & 2J & J\\
J & J-I & 2J & J\\
2J & 2J & 2(J-I) & J\\
J & J & J & J-I
\end{pmatrix}.
\end{equation}
The block in position $(k,l)$, $k\ne l$, depends only on $\max\{k,l\}$; this is the structure that
Section~\ref{sec:pencil} exploits.

On familiar graphs the notation reads as follows. The complete graph is $K_n=G(0\,1^{n-1})$, with
$h=1$; the star is $K_{1,m}=G(0^m1)$; the general threshold graph with one level is the
\emph{complete split graph} $G(0^t1^s)$, the join of a clique on $s$ vertices and an independent
set of size $t$; and the antiregular graph $A_{2h}=G\bigl((01)^h\bigr)$ is the one all of whose
cells are singletons. It is the unique connected graph on $2h$ vertices that has only two vertices
of the same degree~\cite{Mer03}.

\begin{example}[The running example]\label{ex:running}
The graph $G_0=G(0^2\,1\,0\,1^2)$ has signature $(2,1,1,2)$, so $h=2$, $t=s=3$ and $n=6$; its cells
are $U_1=\{v_1,v_2\}$, $V_1=\{v_3\}$, $U_2=\{v_4\}$ and $V_2=\{v_5,v_6\}$. By~\eqref{eq:block},
\[
D(G_0)=\begin{pmatrix}
0&2&1&2&1&1\\ 2&0&1&2&1&1\\ 1&1&0&2&1&1\\ 2&2&2&0&1&1\\ 1&1&1&1&0&1\\ 1&1&1&1&1&0
\end{pmatrix},
\qquad
\det\bigl(xI-D(G_0)\bigr)=(x+1)(x+2)\bigl(x^4-3x^3-20x^2-18x-4\bigr).
\]
The factor $x+2$ comes from the twins $v_1,v_2$, since $D(e_1-e_2)=-2(e_1-e_2)$, and the factor
$x+1$ from the twins $v_5,v_6$. The quartic has the roots $-2.444$, $-0.716$, $-0.351$ and $6.511$,
to three decimals. Hence $\In(D(G_0))=(1,0,5)$, in accordance with Theorem~\ref{thm:known}: here
$\varepsilon=0$, the multiplicities of $-2$ and $-1$ are $t-h=1$ and $s-h=1$, three eigenvalues are
larger than $-1$ and one is smaller than $-2$.
\end{example}

\begin{lemma}\label{lem:induced}
Let $H$ be a connected induced subgraph of $G$ with at least two vertices. Then $H$ is a threshold
graph and $D(H)$ is the principal submatrix of $D(G)$ indexed by the vertices of $H$. In
particular, if $1\le t_i'\le t_i$ and $1\le s_i'\le s_i$ for all $i$, then the distance matrix of
the threshold graph with signature $(t_1',s_1',\dots,t_h',s_h')$ is a principal submatrix of
$D(G)$.
\end{lemma}

\begin{proof}
Listing the vertices of $H$ in the order in which they were created in $G$, each of them is either
adjacent to all the previous ones or to none of them; hence $H$ is a threshold graph. Being
connected, $H$ has diameter at most two, so both in $H$ and in $G$ two distinct vertices of $H$ are
at distance $1$ if they are adjacent and at distance $2$ otherwise. For the last assertion, delete
$t_i-t_i'$ vertices from $U_i$ and $s_i-s_i'$ vertices from $V_i$ for each $i$; the remaining
vertices induce the graph with creation sequence $0^{t_1'}1^{s_1'}\cdots0^{t_h'}1^{s_h'}$, which is
connected.
\end{proof}

\subsection{Tools}\label{sec:tools}

For a symmetric matrix $M$ we write $\In(M)=(\ip(M),\iz(M),\im(M))$, counting eigenvalues with
multiplicity, and for $x\in\R$ we write $\iota(x)$ for the inertia of the $1\times1$ matrix $[x]$,
so that $\In(xI_m)=m\,\iota(x)$. For the distance matrix,
\begin{equation}\label{eq:count}
\In(D-\lambda I)=\bigl(\#\{k:\mu_k>\lambda\},\ \#\{k:\mu_k=\lambda\},\ \#\{k:\mu_k<\lambda\}\bigr).
\end{equation}
Two symmetric matrices $M$ and $M'$ are \emph{congruent}, written $M\cong M'$, if $M'=P^{\T}MP$ for
some nonsingular matrix $P$. For $a\in\R^m$ and $b\in\R^{m-1}$, we denote by $\mathcal J(a;b)$ the
symmetric tridiagonal matrix of order $m$ with diagonal entries $a_1,\dots,a_m$ and with $b_k$ in
positions $(k,k+1)$ and $(k+1,k)$. We use three classical facts, in the following forms.

\begin{lemma}[{see~\cite[Sections~4.3 and~4.5]{HJ13} and~\cite{Hay68}}]\label{lem:tools}
Let $M$ be a symmetric matrix of order $n$.
\begin{enumerate}[label=\textup{(\alph*)},leftmargin=2.2em]
\item \textup{(Sylvester's law of inertia.)} Congruent symmetric matrices have the same inertia.
\item \textup{(Haynsworth.)} If
$M=\bigl[\begin{smallmatrix}M_{11}&M_{12}\\ M_{12}^{\T}&M_{22}\end{smallmatrix}\bigr]$ and $M_{11}$
is nonsingular, then
\begin{equation}\label{eq:haynsworth}
M\cong M_{11}\oplus\bigl(M_{22}-M_{12}^{\T}M_{11}^{-1}M_{12}\bigr),
\end{equation}
and consequently $\In(M)=\In(M_{11})+\In\bigl(M_{22}-M_{12}^{\T}M_{11}^{-1}M_{12}\bigr)$.
\item \textup{(Cauchy interlacing.)} If $B$ is a principal submatrix of $M$ of order $m$, and the
eigenvalues of both matrices are arranged in nonincreasing order, then
$\lambda_k(M)\ge\lambda_k(B)\ge\lambda_{k+n-m}(M)$ for $1\le k\le m$. In particular,
$\ip(M)\ge\ip(B)$ and $\im(M)\ge\im(B)$.\hfill$\square$
\end{enumerate}
\end{lemma}

\section{The reduced pencil}\label{sec:pencil}

In this section we show that $D-\lambda I$ is congruent to two scalar matrices, produced by twin
vertices, and a symmetric tridiagonal matrix of order $2h$ whose entries are explicit functions of
$\lambda$ and the signature. We use the cells $X_k$, their sizes $m_k$ and the numbers $c_k$ of
Section~\ref{sec:structure}, so that $(m_1,\dots,m_{2h})=(t_1,s_1,\dots,t_h,s_h)$. Recall that $c_k$
is the distance between two distinct vertices of $X_k$, and also the distance between a vertex of
$X_k$ and a vertex of any earlier cell. For $\lambda\in\R$ let
\begin{equation}\label{eq:gamma}
\gamma_k(\lambda)=\frac{\lambda+c_k}{m_k}\quad(1\le k\le 2h),\qquad
\Gamma(\lambda)=\diag\bigl(\gamma_1(\lambda),\dots,\gamma_{2h}(\lambda)\bigr),
\end{equation}
that is, $\gamma_{2i-1}(\lambda)=(\lambda+2)/t_i$ and $\gamma_{2i}(\lambda)=(\lambda+1)/s_i$. Let
further $\sigma_k=c_k-c_{k+1}=(-1)^{k+1}$ for $1\le k<2h$ and $\sigma_{2h}=c_{2h}=1$, let
$\Sigma=\diag(\sigma_1,\dots,\sigma_{2h})=\diag(1,-1,\dots,1,-1,1,1)$, and let $E$ be the matrix of
order $2h$ with $E_{kk}=1$, $E_{k,k+1}=-1$ and all other entries zero. The \emph{reduced pencil} of
$G$ is
\begin{equation}\label{eq:T}
T(\lambda)=\Sigma-E\,\Gamma(\lambda)\,E^{\T}
=\mathcal J\bigl(a(\lambda);b(\lambda)\bigr),\qquad
a_k=\sigma_k-\gamma_k-\gamma_{k+1},\quad b_k=\gamma_{k+1},
\end{equation}
where $\gamma_{2h+1}=0$. The second equality holds because
$E\,\Gamma E^{\T}=\gamma_1e_1e_1^{\T}+\sum_{k=2}^{2h}\gamma_k(e_k-e_{k-1})(e_k-e_{k-1})^{\T}$, where
$e_1,\dots,e_{2h}$ are the standard basis vectors. For instance, for $h=2$, writing
$\alpha_i=(\lambda+2)/t_i$ and $\beta_i=(\lambda+1)/s_i$,
\begin{equation}\label{eq:Th2}
T(\lambda)=\begin{pmatrix}
1-\alpha_1-\beta_1 & \beta_1 & 0 & 0\\
\beta_1 & -1-\beta_1-\alpha_2 & \alpha_2 & 0\\
0 & \alpha_2 & 1-\alpha_2-\beta_2 & \beta_2\\
0 & 0 & \beta_2 & 1-\beta_2
\end{pmatrix}.
\end{equation}

\begin{lemma}\label{lem:twins}
Let $x\ne y$ be two vertices of the same cell $X_k$. Then
$D(e_x-e_y)=-c_k\,(e_x-e_y)$.
\end{lemma}

\begin{proof}
Let $z\notin\{x,y\}$. The vertices of a cell are consecutive in the order of creation and have the
same bit, so~\eqref{eq:dist} gives $d(z,x)=d(z,y)$: both distances equal $2-b_z$ if $z$ was created
after $x$ or after $y$, and both equal $2-b_x=2-b_y$ otherwise. Moreover $d(x,y)=c_k$. Hence the
coordinates of $D(e_x-e_y)$ are $0$ at $z\notin\{x,y\}$, $-c_k$ at $x$ and $c_k$ at $y$.
\end{proof}

\begin{theorem}[Reduction]\label{thm:reduction}
Let $G$ be a connected threshold graph with signature $(t_1,s_1,\dots,t_h,s_h)$ and distance matrix
$D$. For every $\lambda\in\R$,
\begin{equation}\label{eq:reduction}
D-\lambda I\ \cong\ \bigl(-(\lambda+2)\,I_{t-h}\bigr)\oplus\bigl(-(\lambda+1)\,I_{s-h}\bigr)\oplus T(\lambda).
\end{equation}
Consequently,
\begin{equation}\label{eq:inertia}
\In(D-\lambda I)=(t-h)\,\iota(-\lambda-2)+(s-h)\,\iota(-\lambda-1)+\In\bigl(T(\lambda)\bigr).
\end{equation}
\end{theorem}

The proof consists of two congruences. Step~1 replaces, inside each cell, the coordinates of the
vertices by their differences and their average; the differences are eigenvectors and split off
the scalar part, and the averages leave a matrix of order $2h$. Step~2 takes consecutive
differences of the cells, which makes that matrix tridiagonal.

\begin{proof}
\emph{Step 1: twins.} Let $x_1,\dots,x_m$ be the vertices of the cell $X_k$, $m=m_k$, and put
\[
f^{(k)}_j=e_{x_j}-e_{x_{j+1}}\quad(1\le j\le m-1),\qquad r_k=\frac1m\sum_{j=1}^{m}e_{x_j}.
\]
These $m$ vectors form a basis of the coordinate subspace $\R^{X_k}$, the vectors $f^{(k)}_j$
spanning its vectors with zero coordinate sum. Let $Q$ be the nonsingular matrix of order $n$
whose columns are all the vectors $f^{(k)}_j$, cell after cell, followed by $r_1,\dots,r_{2h}$. We
compute $Q^{\T}(D-\lambda I)Q$.

By Lemma~\ref{lem:twins}, $(D-\lambda I)f^{(k)}_j=-(\lambda+c_k)f^{(k)}_j$, so
$w^{\T}(D-\lambda I)f^{(k)}_j=-(\lambda+c_k)\,w^{\T}f^{(k)}_j$ for every vector $w$. Now
$f^{(k)}_j$ is orthogonal to every $r_l$ and to every $f^{(l)}_{j'}$ with $l\ne k$. Hence the rows
and columns of $Q^{\T}(D-\lambda I)Q$ indexed by the vectors $f^{(k)}_1,\dots,f^{(k)}_{m_k-1}$
vanish outside the diagonal block of these vectors, and this block equals $-(\lambda+c_k)F_k$,
where $F_k$ is the Gram matrix of $f^{(k)}_1,\dots,f^{(k)}_{m_k-1}$. Since $F_k$ is positive
definite, $-(\lambda+c_k)F_k\cong-(\lambda+c_k)I_{m_k-1}$.

The number $r_k^{\T}(D-\lambda I)r_l$ is the average of the entries of $D-\lambda I$ in the block
$X_k\times X_l$. For $k<l$ all these entries equal $c_l$. For $k=l$ there are $m_k$ entries equal
to $-\lambda$ and $m_k(m_k-1)$ entries equal to $c_k$, and the average is
$c_k-(\lambda+c_k)/m_k=c_k-\gamma_k(\lambda)$. Therefore
\[
Q^{\T}(D-\lambda I)Q=\bigoplus_{k=1}^{2h}\bigl(-(\lambda+c_k)F_k\bigr)\ \oplus\
\bigl(C-\Gamma(\lambda)\bigr),\qquad C=\bigl[c_{\max\{k,l\}}\bigr]_{k,l=1}^{2h}.
\]
As $\sum_{k\text{ odd}}(m_k-1)=t-h$ and $\sum_{k\text{ even}}(m_k-1)=s-h$, we conclude that
\[
D-\lambda I\ \cong\ \bigl(-(\lambda+2)I_{t-h}\bigr)\oplus\bigl(-(\lambda+1)I_{s-h}\bigr)\oplus
\bigl(C-\Gamma(\lambda)\bigr).
\]

\emph{Step 2: differences.} We claim that $ECE^{\T}=\Sigma$. Rows $k$ and $k+1$ of $C$ agree in the
columns $l\ge k+1$, and row $k$ of $C$ is constant, equal to $c_k$, in the columns $l\le k$. Hence,
for $k<2h$, row $k$ of $EC$, which is the difference of rows $k$ and $k+1$ of $C$, equals
$(c_k-c_{k+1})(1,\dots,1,0,\dots,0)$ with $k$ ones, while row $2h$ of $EC$ is $c_{2h}(1,\dots,1)$.
Multiplication by $E^{\T}$ on the right replaces each column but the last by its difference with
the next column; this turns $(1,\dots,1,0,\dots,0)$ with $k$ ones into $e_k^{\T}$. Thus
\[
ECE^{\T}=\diag(c_1-c_2,\dots,c_{2h-1}-c_{2h},c_{2h})=\Sigma,\qquad
E\bigl(C-\Gamma(\lambda)\bigr)E^{\T}=\Sigma-E\,\Gamma(\lambda)E^{\T}=T(\lambda).
\]
Since $E$ is nonsingular, \eqref{eq:reduction} follows, and~\eqref{eq:inertia} follows
from~\eqref{eq:reduction} by Lemma~\ref{lem:tools}(a).
\end{proof}

\begin{remark}\label{rem:provenance}
Both steps of the proof are classical in spirit. Step~1 is the reduction modulo twin vertices.
Indeed, let $\Pi=\diag(m_1,\dots,m_{2h})$. The matrix $B=\Pi^{1/2}(C-\Gamma(0))\Pi^{1/2}$ is the
symmetrized form of the quotient matrix of $D$ with respect to the partition into cells, which is
the starting point of~\cite{LHL18,AAKS21,LMT23,DGMP22}, and
$C-\Gamma(\lambda)=\Pi^{-1/2}(B-\lambda I)\Pi^{-1/2}$ because
$\Gamma(\lambda)=\Gamma(0)+\lambda\Pi^{-1}$. The
congruence by $E$ in Step~2 is the one used by Bapat~\cite[Theorem~1]{Bapat13} to tridiagonalize
matrices of the form $[\alpha_{\max\{p,q\}}]$ with zero diagonal, which he calls adjacency matrices
of generalized threshold graphs; by~\eqref{eq:dist}, $D$ itself is such a matrix. The point of
Theorem~\ref{thm:reduction} is that the two steps can be combined into a congruence that is valid
for all $\lambda$ and has the closed form~\eqref{eq:T}.
\end{remark}

\begin{corollary}\label{cor:det}
For every $\lambda\in\R$,
\[
\det(D-\lambda I)=(-\lambda-2)^{t-h}\,(-\lambda-1)^{s-h}\,\Bigl(\prod_{i=1}^{h}t_is_i\Bigr)\det T(\lambda).
\]
\end{corollary}

\begin{proof}
With the notation of the proof of Theorem~\ref{thm:reduction},
\[
\det\bigl(Q^{\T}(D-\lambda I)Q\bigr)=\prod_{k=1}^{2h}\bigl(-(\lambda+c_k)\bigr)^{m_k-1}\det F_k\cdot
\det\bigl(C-\Gamma(\lambda)\bigr),
\]
and $\det(C-\Gamma(\lambda))=\det T(\lambda)$ because $\det E=1$. The matrix $F_k$ is tridiagonal
of order $m_k-1$, with diagonal entries $2$ and off-diagonal entries $-1$, and its determinant is
$m_k$. Finally, the Gram matrix of $f^{(k)}_1,\dots,f^{(k)}_{m_k-1},r_k$ is
$F_k\oplus[1/m_k]$, of determinant $1$; hence $\det(Q^{\T}Q)=1$ and
$\det\bigl(Q^{\T}(D-\lambda I)Q\bigr)=\det(D-\lambda I)$.
\end{proof}

\begin{example}[The running example, continued]\label{ex:runningT}
For $G_0=G(0^2\,1\,0\,1^2)$ we have $(\alpha_1,\beta_1,\alpha_2,\beta_2)=
\bigl(\tfrac{\lambda+2}{2},\,\lambda+1,\,\lambda+2,\,\tfrac{\lambda+1}{2}\bigr)$ in~\eqref{eq:Th2}.
At $\lambda=0$,
\[
T(0)=\mathcal J\bigl((-1,-4,-\tfrac32,\tfrac12);\,(1,2,\tfrac12)\bigr),
\]
and Gaussian elimination along the diagonal produces the pivots $-1$, $-3$, $-\tfrac16$ and $2$,
so $\In(T(0))=(1,0,3)$. The scalar part of~\eqref{eq:reduction} consists of $t-h=1$ entry
$-2$ and $s-h=1$ entry $-1$, so~\eqref{eq:inertia} gives $\In(D(G_0))=(1,0,5)$, as found in
Example~\ref{ex:running}. Finally, $\det T(\lambda)=\tfrac14(\lambda^4-3\lambda^3-20\lambda^2-18\lambda-4)$
and $\prod_it_is_i=4$, so Corollary~\ref{cor:det} recovers the characteristic polynomial of
Example~\ref{ex:running}.
\end{example}

\begin{remark}\label{rem:pencil}
The reduced pencil is linear in $\lambda$: $T(\lambda)=T(0)-\lambda K$ with $K=E\,\Pi^{-1}E^{\T}$
positive definite. By Corollary~\ref{cor:det}, a number $\lambda\notin\{-1,-2\}$ is a distance
eigenvalue of $G$ if and only if $\det T(\lambda)=0$, and the $2h$ roots of $\det T(\lambda)$ are the
eigenvalues of the quotient matrix $B$ of Remark~\ref{rem:provenance}. The quadratic form of
$T(\lambda)$ is $\sum_k\sigma_kx_k^2-\gamma_1x_1^2-\sum_{k\ge2}\gamma_k(x_k-x_{k-1})^2$, so
$T(\lambda)$ is the diagonal matrix of signs $\Sigma$ minus the weighted Laplacian of a path,
grounded at one end.
\end{remark}

\section{The algorithm}\label{sec:algorithm}

By Theorem~\ref{thm:reduction}, computing $\In(D-\lambda I)$ amounts to computing the inertia of
the tridiagonal matrix $T(\lambda)$. For a tridiagonal matrix this is done by Gaussian elimination
along the diagonal, and the only care needed concerns vanishing pivots. The following lemma is
standard; we state it in the form we use and include the short proof for completeness.

\begin{lemma}\label{lem:sweep}
Let $M=\mathcal J(a;b)$ be a symmetric tridiagonal matrix of order $m$. For $1\le k\le m$ and
$d\in\R$, let $M_k(d)$ be the principal submatrix of $M$ on the indices $k,\dots,m$ with its first
diagonal entry $a_k$ replaced by $d$; thus $M=M_1(a_1)$. Let $k<m$.
\begin{enumerate}[label=\textup{(\roman*)},leftmargin=2.2em]
\item If $d\ne0$, then $M_k(d)\cong[d]\oplus M_{k+1}\bigl(a_{k+1}-b_k^2/d\bigr)$.
\item If $d=0$ and $b_k=0$, then $M_k(0)=[0]\oplus M_{k+1}(a_{k+1})$.
\item If $d=0$ and $b_k\ne0$, then
$M_k(0)\cong\bigl[\begin{smallmatrix}0&b_k\\ b_k&a_{k+1}\end{smallmatrix}\bigr]\oplus
M_{k+2}(a_{k+2})$, where the last summand is absent if $k+1=m$, and the $2\times2$ block has
inertia $(1,0,1)$.
\end{enumerate}
\end{lemma}

\begin{proof}
(i) Apply~\eqref{eq:haynsworth} to $M_k(d)$ with $M_{11}=[d]$. All entries of the row $M_{12}$
vanish except possibly the first one, which is $b_k$, so the Schur complement is $M_{k+1}(a_{k+1})$
with $b_k^2/d$ subtracted from its first diagonal entry. (ii) In this case the first row and the
first column of $M_k(0)$ vanish. (iii) Let
$B=\bigl[\begin{smallmatrix}0&b_k\\ b_k&a_{k+1}\end{smallmatrix}\bigr]$. Since $\det B=-b_k^2<0$,
$B$ is nonsingular and has one positive and one negative eigenvalue. If $k+1<m$,
apply~\eqref{eq:haynsworth} with $M_{11}=B$: all entries of $M_{12}$ vanish except possibly the
entry $b_{k+1}$ in position $(2,1)$, so
$M_{12}^{\T}B^{-1}M_{12}=b_{k+1}^2\,(B^{-1})_{22}\,e_1e_1^{\T}=0$, because
$(B^{-1})_{22}=B_{11}/\det B=0$. Hence the Schur complement is $M_{k+2}(a_{k+2})$.
\end{proof}

\begin{algorithm}[t]
\caption{Inertia of $D-\lambda I$ for a connected threshold graph}\label{alg:inertia}
\begin{algorithmic}[1]
\Require the signature $(m_1,\dots,m_{2h})=(t_1,s_1,\dots,t_h,s_h)$ and a number $\lambda$
\Ensure $(\ip,\iz,\im)=\In(D-\lambda I)$
\State $\gamma_k\gets(\lambda+c_k)/m_k$ for $1\le k\le 2h$, where $c_k=2$ for odd $k$ and $c_k=1$
for even $k$; \ $\gamma_{2h+1}\gets0$ \label{ln:gamma}
\State $a_k\gets\sigma_k-\gamma_k-\gamma_{k+1}$ for $1\le k\le 2h$, where $\sigma_k=(-1)^{k+1}$ for
$k<2h$ and $\sigma_{2h}=1$ \label{ln:a}
\State $(\ip,\iz,\im)\gets(t-h)\,\iota(-\lambda-2)+(s-h)\,\iota(-\lambda-1)$ \label{ln:twins}
\State $k\gets1$; \ $d\gets a_1$ \label{ln:start}
\While{$k<2h$}
  \If{$d\ne0$} \label{ln:c1}
     \State $(\ip,\iz,\im)\gets(\ip,\iz,\im)+\iota(d)$; \ $d\gets a_{k+1}-\gamma_{k+1}^2/d$; \ $k\gets k+1$ \label{ln:c1b}
  \ElsIf{$\gamma_{k+1}=0$} \label{ln:c2}
     \State $\iz\gets\iz+1$; \ $d\gets a_{k+1}$; \ $k\gets k+1$ \label{ln:c2b}
  \Else \label{ln:c3}
     \State $\ip\gets\ip+1$; \ $\im\gets\im+1$
     \If{$k+1=2h$}
        \State \Return $(\ip,\iz,\im)$ \label{ln:c3ret}
     \EndIf
     \State $d\gets a_{k+2}$; \ $k\gets k+2$ \label{ln:c3b}
  \EndIf
\EndWhile
\State \Return $(\ip,\iz,\im)+\iota(d)$ \label{ln:last}
\end{algorithmic}
\end{algorithm}

Starting from $(k,d)=(1,a_1)$ and applying the lemma repeatedly, one reaches the last index after
at most $m-1$ steps, having read off $\In(M)$; the numbers $d$ that occur are called the
\emph{pivots} of $M$. If the leading principal minors $q_1,\dots,q_{m-1}$ of $M$ are all nonzero,
then only case~(i) occurs, and the pivots are
\begin{equation}\label{eq:jacobi}
d_k=\frac{q_k}{q_{k-1}}\quad(1\le k\le m),\qquad q_0=1,\qquad q_{k+1}=a_{k+1}q_k-b_k^2q_{k-1},
\end{equation}
as one sees by induction from $d_{k+1}=a_{k+1}-b_k^2/d_k$. In particular, if also $q_m\ne0$, then
$\im(M)$ is the number of sign changes in the sequence $1,q_1,\dots,q_m$. With $M=T(\lambda)$, the
procedure is Algorithm~\ref{alg:inertia}.

\begin{theorem}\label{thm:algorithm}
For every connected threshold graph $G$ with $h$ levels and every $\lambda\in\R$,
Algorithm~\ref{alg:inertia} returns $\In(D-\lambda I)$, that is, the numbers of distance
eigenvalues of $G$ that are larger than, equal to, and smaller than $\lambda$. It performs $O(h)$
arithmetic operations and comparisons.
\end{theorem}

\begin{proof}
Lines~\ref{ln:gamma}--\ref{ln:a} compute the entries of $T(\lambda)=\mathcal J(a;b)$,
$b_k=\gamma_{k+1}$, see~\eqref{eq:T}. Line~\ref{ln:twins} accounts for the first two summands
in~\eqref{eq:inertia}. Lines~\ref{ln:start}--\ref{ln:last} apply Lemma~\ref{lem:sweep} to
$M=T(\lambda)$: lines~\ref{ln:c1}--\ref{ln:c1b}, \ref{ln:c2}--\ref{ln:c2b} and
\ref{ln:c3}--\ref{ln:c3b} are the cases (i), (ii) and (iii), and line~\ref{ln:last} adds the
inertia of the last $1\times1$ block $M_{2h}(d)=[d]$. By Sylvester's law the result is
$\In(T(\lambda))$ plus the contribution of line~\ref{ln:twins}, which is $\In(D-\lambda I)$
by~\eqref{eq:inertia}; the interpretation in terms of eigenvalues is~\eqref{eq:count}. Each of the
lines~\ref{ln:gamma}--\ref{ln:twins} costs $O(h)$ operations, and each passage through the loop
costs $O(1)$ operations and increases $k$.
\end{proof}

\paragraph{Cost model.}
The input of Algorithm~\ref{alg:inertia} is the signature, that is, $2h$ integers, and the count
in Theorem~\ref{thm:algorithm} does not depend on their size; this is the difference with the
algorithms of~\cite{JTT13b,Du18}, which perform one step per vertex. The count refers to
operations in an ordered field containing $\lambda$; the algorithm uses nothing else, so it also
returns exact inertias at algebraic values of $\lambda$. Over the rational numbers the pivots grow
with $k$: by~\eqref{eq:jacobi} and Hadamard's inequality, the numerator and the denominator of
$d_k$ have $O(k\ell)$ bits, where $\ell$ bounds the bit lengths of $m_1,\dots,m_{2h}$ and of the
numerator and denominator of $\lambda$. We therefore make no claim about bit complexity.

\begin{corollary}\label{cor:count}
Let $G$ be a connected threshold graph with $h$ levels. For $\alpha<\beta$, the number of distance
eigenvalues of $G$ in the open interval $(\alpha,\beta)$ is
$\im(D-\beta I)-\im(D-\alpha I)-\iz(D-\alpha I)$; it is obtained from two runs of
Algorithm~\ref{alg:inertia}, that is, with $O(h)$ operations.
\end{corollary}

\begin{proof}
This follows from~\eqref{eq:count}.
\end{proof}

All distance eigenvalues of $G$ lie in $[-2(n-1),2(n-1)]$, because the row sums of $D$ are at most
$2(n-1)$. Hence Corollary~\ref{cor:count}, combined with bisection~\cite{Par98}, locates any
prescribed distance eigenvalue of $G$ within $\varepsilon$ using $O\bigl(h\log(n/\varepsilon)\bigr)$
operations.

\begin{example}\label{ex:pivots}
For the antiregular graph $A_{10}=G\bigl((01)^5\bigr)$ and $\lambda=0$ we have
$\gamma=(2,1,2,1,\dots,2,1)$ and
\[
T(0)=\mathcal J\bigl((-2,-4,-2,-4,-2,-4,-2,-4,-2,0);\,(1,2,1,2,1,2,1,2,1)\bigr).
\]
No pivot vanishes, and the pivots are
\[
-2,\ -\tfrac72,\ -\tfrac67,\ -\tfrac{17}{6},\ -\tfrac{10}{17},\ -\tfrac{23}{10},\ -\tfrac{6}{23},\
-\tfrac16,\ 22,\ -\tfrac1{22}.
\]
Since $t=s=h=5$, line~\ref{ln:twins} contributes nothing, and $\In(D(A_{10}))=(1,0,9)$.
\end{example}

\begin{remark}\label{rem:du}
A \emph{cograph} is a graph with no induced path on four vertices; it is encoded by its
\emph{cotree}, a rooted tree whose leaves are the vertices and whose internal nodes record disjoint
unions and joins. The algorithm of Du~\cite{Du18}, which generalizes that of~\cite{JTT13b},
diagonalizes $D+xI$ for a cograph by merging sibling leaves of its cotree. For a threshold graph,
merging first the leaves of each cell is Step~1 of the proof of Theorem~\ref{thm:reduction}, and
the remaining merges produce the pivots of Algorithm~\ref{alg:inertia}, with $\lambda=-x$; the
exceptional subcase of~\cite{Du18} corresponds to step~(iii) of Lemma~\ref{lem:sweep}. We confirmed
this correspondence by computer (Remark~\ref{rem:computer}) but do not use it.
\end{remark}

\begin{remark}[Computer verification]\label{rem:computer}
All statements of this paper that can be decided by a finite computation were checked by computer,
in exact arithmetic, against a reference that shares no code and no formula with
Algorithm~\ref{alg:inertia}. In the reference, the graph is built from its creation sequence, $D$
is computed by breadth-first search, its characteristic polynomial is computed over the integers,
and $\In(D-\lambda I)$, for rational $\lambda$, is read off from the shifted polynomial by
Descartes' rule of signs, which is exact for polynomials with only real roots.
\end{remark}

\section{A short proof of Theorem~\ref{thm:known}}\label{sec:layout}

As a first application of the reduced pencil, we recover the known shape of the distance spectrum.
The off-diagonal entries of $T(\lambda)$ are $\gamma_2(\lambda),\dots,\gamma_{2h}(\lambda)$, and
$\gamma_k(\lambda)$ vanishes exactly at $\lambda=-c_k$. Hence every second off-diagonal entry
vanishes at $\lambda=-1$, the others vanish at $\lambda=-2$, and at these two values $T(\lambda)$
is a direct sum of blocks of order at most two. This gives the inertia of $D$ shifted by $-1$ and
$-2$, from which Theorem~\ref{thm:known} follows. Part~(c) of Theorem~\ref{thm:known} was also
announced in~\cite{JTT13b}, and the multiplicities of $-1$ and $-2$ are also in~\cite{LMT23}.

\begin{theorem}\label{thm:layout}
Let $G$ be a connected threshold graph with signature $(t_1,s_1,\dots,t_h,s_h)$, and let
$\varepsilon=1$ if $t_1=1$ and $\varepsilon=0$ if $t_1\ge2$. Then the inertia of $D+I$ is
$(h+1-\varepsilon,\ s-h+\varepsilon,\ t-1)$ and the inertia of $D+2I$ is $(s+1,\ t-h,\ h-1)$.
\end{theorem}

\begin{proof}
At $\lambda=-1$ we have $\gamma_{2i}=0$ and $\gamma_{2i-1}=1/t_i$ for all $i$. Thus
$b_{2i-1}=\gamma_{2i}=0$, and by~\eqref{eq:T}
\[
T(-1)=[a_1]\oplus B_1\oplus\dots\oplus B_{h-1}\oplus[a_{2h}],\qquad
B_i=\begin{pmatrix}a_{2i}&b_{2i}\\ b_{2i}&a_{2i+1}\end{pmatrix}
=\begin{pmatrix}-1-\tau&\tau\\ \tau&1-\tau\end{pmatrix},
\]
where $\tau=1/t_{i+1}$, $a_1=1-1/t_1$ and $a_{2h}=1$. Since $\det B_i=-(1+\tau)(1-\tau)-\tau^2=-1$,
each $B_i$ has inertia $(1,0,1)$, and $a_1$ is positive if $t_1\ge2$ and zero if $t_1=1$. Hence
$\In(T(-1))=(h+1-\varepsilon,\varepsilon,h-1)$, and~\eqref{eq:inertia} with
$\iota(-\lambda-2)=(0,0,1)$ and $\iota(-\lambda-1)=(0,1,0)$ gives the inertia of $D+I$.

At $\lambda=-2$ we have $\gamma_{2i-1}=0$ and $\gamma_{2i}=-1/s_i$. Thus $b_{2i}=\gamma_{2i+1}=0$
and
\[
T(-2)=B_1'\oplus\dots\oplus B_h',\qquad
B_i'=\begin{pmatrix}a_{2i-1}&b_{2i-1}\\ b_{2i-1}&a_{2i}\end{pmatrix}
=\begin{pmatrix}1+\rho&-\rho\\ -\rho&\sigma_{2i}+\rho\end{pmatrix},\qquad \rho=\frac1{s_i}.
\]
For $i<h$ we have $\sigma_{2i}=-1$ and $\det B_i'=(1+\rho)(\rho-1)-\rho^2=-1$, so $B_i'$ has inertia
$(1,0,1)$; for $i=h$ we have $\sigma_{2h}=1$ and $B_h'$ has the eigenvalues $1$ and $1+2\rho$.
Hence $\In(T(-2))=(h+1,0,h-1)$, and~\eqref{eq:inertia} with $\iota(-\lambda-2)=(0,1,0)$ and
$\iota(-\lambda-1)=(1,0,0)$ gives the inertia of $D+2I$.
\end{proof}

\begin{proof}[Proof of Theorem~\ref{thm:known}]

(a) and (b) The multiplicities and the two counts are read off from Theorem~\ref{thm:layout}
and~\eqref{eq:count}. The number of eigenvalues that are at most $-2$ is $(t-h)+(h-1)=t-1$, and
this is also the number of eigenvalues smaller than $-1$; so there is no eigenvalue in $(-2,-1)$.

(c) Let $\lambda\notin\{-1,-2\}$. Then $\gamma_k(\lambda)\ne0$ for all $k$, so all off-diagonal
entries of $T(\lambda)$ are nonzero. Deleting the first row and the last column of $T(\lambda)$
leaves an upper triangular matrix with diagonal entries $b_1,\dots,b_{2h-1}$, which is nonsingular;
hence $T(\lambda)$ has rank at least $2h-1$ and $\iz(T(\lambda))\le1$. Since $\iota(-\lambda-2)$
and $\iota(-\lambda-1)$ have no zero component, \eqref{eq:inertia} gives
$\iz(D-\lambda I)=\iz(T(\lambda))\le1$.
\end{proof}

\begin{corollary}\label{cor:minus}
Let $G$ be a connected threshold graph on $n\ge2$ vertices.
\begin{enumerate}[label=\textup{(\alph*)},leftmargin=2.2em]
\item The number $-1$ is not a distance eigenvalue of $G$ if and only if $s_1=\dots=s_h=1$ and
$t_1\ge2$.
\item The number $-2$ is not a distance eigenvalue of $G$ if and only if $t_1=\dots=t_h=1$.
\item At least one of the numbers $-1$ and $-2$ is a distance eigenvalue of $G$.
\end{enumerate}
\end{corollary}

\begin{proof}
Parts (a) and (b) restate Theorem~\ref{thm:known}(a): $s-h+\varepsilon=0$ if and only if $s=h$ and
$\varepsilon=0$, and $t-h=0$ if and only if all $t_i$ equal $1$. If $-2$ is not an eigenvalue, then
$t_1=1$ by~(b), hence $\varepsilon=1$ and $-1$ is an eigenvalue; this proves~(c).
\end{proof}

\section{The dual matrix and the proof of Theorem~\ref{thm:main}(c)}\label{sec:dual}

The reduced pencil has a dual counterpart whose diagonal is the signature itself, corrected at both
ends; it is the more convenient of the two for reading off spectral statements. For
$\lambda\in\R\setminus(-2,-1)$ let $\omega(\lambda)=\sqrt{(\lambda+1)(\lambda+2)}$ and let
\begin{equation}\label{eq:S}
S_\lambda=\mathcal J\bigl((t_1-2-\lambda,\ s_1,\ t_2,\ s_2,\ \dots,\ t_h,\ s_h-2-2\lambda);\
(\omega(\lambda),\dots,\omega(\lambda))\bigr)
\end{equation}
be the symmetric tridiagonal matrix of order $2h$ whose diagonal is the signature of $G$ with its
first entry decreased by $\lambda+2$ and its last entry decreased by $2(\lambda+1)$, and whose
off-diagonal entries all equal $\omega(\lambda)$; we call it the \emph{dual matrix}. For $h=1$ the
diagonal is
$(t_1-2-\lambda,\ s_1-2-2\lambda)$. This is the matrix $S_x$ of Alazemi et
al.~\cite[Section~3]{AAKS21}, who derived it from the quotient matrix of $D$ by row operations,
showed that its determinant is, up to sign, the characteristic polynomial of the quotient matrix,
and used its positive definiteness to obtain eigenvalue-free intervals. We now show that
$S_\lambda$ determines the inertia of $D-\lambda I$ outside $[-2,-1]$.

\begin{theorem}\label{thm:dual}
Let $G$ be a connected threshold graph on $n$ vertices with $h$ levels.
\begin{enumerate}[label=\textup{(\alph*)},leftmargin=2.2em]
\item If $\lambda>-1$, then
$\In(D-\lambda I)=\bigl(\ip(S_\lambda)-h+1,\ \iz(S_\lambda),\ \im(S_\lambda)+n-h-1\bigr)$.
\item If $\lambda<-2$, then
$\In(D-\lambda I)=\bigl(\im(S_\lambda)+n-h+1,\ \iz(S_\lambda),\ \ip(S_\lambda)-h-1\bigr)$.
\item For all $\lambda\in\R$, $\det T(\lambda)=(-1)^{h-1}\det(S_\lambda)\big/\prod_{i=1}^{h}t_is_i$,
where $\det S_\lambda$ denotes the polynomial in $\lambda$ obtained by expanding the determinant
of~\eqref{eq:S}, which involves $\omega(\lambda)$ only through $\omega(\lambda)^2$.
\end{enumerate}
\end{theorem}

The idea of the proof is to realize $T(\lambda)$ and a second tridiagonal matrix $Z(\lambda)$ as the
two Schur complements of one matrix of order $4h$, so that their inertias determine each other, and
then to transform $Z(\lambda)$ into $\pm S_\lambda$ by a diagonal congruence.

\begin{proof}
Let $\lambda\notin\{-1,-2\}$, so that $\Gamma=\Gamma(\lambda)$ is nonsingular, and consider the
symmetric matrix of order $4h$
\[
\mathcal M=\begin{pmatrix}\Sigma&E\\ E^{\T}&\Gamma^{-1}\end{pmatrix}.
\]
Applying~\eqref{eq:haynsworth} to $\mathcal M$ with respect to the block $\Sigma=\Sigma^{-1}$, and
then, after interchanging the two blocks, with respect to the block $\Gamma^{-1}$, we obtain
\[
\In(\Sigma)+\In\bigl(\Gamma^{-1}-E^{\T}\Sigma E\bigr)=\In(\mathcal M)
=\In(\Gamma^{-1})+\In\bigl(\Sigma-E\,\Gamma E^{\T}\bigr),
\]
that is,
\begin{equation}\label{eq:duality}
\In\bigl(T(\lambda)\bigr)=\In(\Sigma)+\In\bigl(Z(\lambda)\bigr)-\In\bigl(\Gamma(\lambda)\bigr),
\qquad Z(\lambda)=\Gamma(\lambda)^{-1}-E^{\T}\Sigma E.
\end{equation}
Here $\In(\Sigma)=(h+1,0,h-1)$. The columns of $E$ are $e_1$ and $e_k-e_{k-1}$ for $2\le k\le 2h$,
so $E^{\T}\Sigma E$ is tridiagonal with diagonal entries $\sigma_k+\sigma_{k-1}$ (where
$\sigma_0=0$) and off-diagonal entries $-\sigma_k$ in positions $(k,k+1)$ and $(k+1,k)$. Since
$\sigma_k+\sigma_{k-1}$ equals $1$ for $k=1$, $0$ for $2\le k\le 2h-1$, and $2$ for $k=2h$,
\[
Z(\lambda)=\mathcal J\Bigl(\Bigl(\frac{m_1}{\lambda+2}-1,\ \frac{m_2}{\lambda+1},\
\frac{m_3}{\lambda+2},\ \dots,\ \frac{m_{2h-1}}{\lambda+2},\ \frac{m_{2h}}{\lambda+1}-2\Bigr);\
(\sigma_1,\dots,\sigma_{2h-1})\Bigr).
\]

(a) Let $\lambda>-1$, and let $\Lambda=\diag\bigl(\sqrt{\lambda+c_1},\dots,\sqrt{\lambda+c_{2h}}\bigr)$.
The matrix $\Lambda Z(\lambda)\Lambda$ has the same diagonal as $S_\lambda$, and its off-diagonal
entries are $\sigma_k\sqrt{(\lambda+c_k)(\lambda+c_{k+1})}=\sigma_k\,\omega(\lambda)$. Let
$\Theta=\diag(\theta_1,\dots,\theta_{2h})$ with $\theta_1=1$ and $\theta_{k+1}=\sigma_k\theta_k$.
Then $\Theta\Lambda Z(\lambda)\Lambda\Theta=S_\lambda$, so $Z(\lambda)\cong S_\lambda$. Since
$\Gamma(\lambda)$ is positive definite, \eqref{eq:duality} gives
$\In(T(\lambda))=\bigl(\ip(S_\lambda)-h+1,\ \iz(S_\lambda),\ \im(S_\lambda)+h-1\bigr)$, and~(a)
follows from~\eqref{eq:inertia}, in which $\iota(-\lambda-2)=\iota(-\lambda-1)=(0,0,1)$.

(b) Let $\lambda<-2$, and let now
$\Lambda=\diag\bigl(\sqrt{-\lambda-c_1},\dots,\sqrt{-\lambda-c_{2h}}\bigr)$. The diagonal of
$\Lambda Z(\lambda)\Lambda$ is the negative of the diagonal of $S_\lambda$, and its off-diagonal
entries are $\sigma_k\,\omega(\lambda)$. With $\theta_1=1$ and $\theta_{k+1}=-\sigma_k\theta_k$ we get
$\Theta\Lambda Z(\lambda)\Lambda\Theta=-S_\lambda$, so $Z(\lambda)\cong-S_\lambda$. Since
$\Gamma(\lambda)$ is negative definite, \eqref{eq:duality} gives
$\In(T(\lambda))=\bigl(\im(S_\lambda)+h+1,\ \iz(S_\lambda),\ \ip(S_\lambda)-h-1\bigr)$, and~(b)
follows from~\eqref{eq:inertia} with $\iota(-\lambda-2)=\iota(-\lambda-1)=(1,0,0)$.

(c) Evaluating $\det\mathcal M$ by the two Schur complements gives
$\det\Sigma\cdot\det Z(\lambda)=\det\Gamma(\lambda)^{-1}\cdot\det T(\lambda)$ for
$\lambda\notin\{-1,-2\}$. Here $\det\Sigma=(-1)^{h-1}$ and
$\det\Gamma(\lambda)=(\lambda+2)^h(\lambda+1)^h\big/\prod_k m_k$. The determinant of a tridiagonal
matrix depends on its off-diagonal entries only through their squares, so for $\lambda>-1$ the
computation in~(a) yields $\det S_\lambda=\det(\Lambda Z(\lambda)\Lambda)
=(\lambda+2)^h(\lambda+1)^h\det Z(\lambda)$. Combining these identities,
$\det T(\lambda)=(-1)^{h-1}\det(S_\lambda)/\prod_km_k$ for $\lambda>-1$, and since both sides are
polynomials in $\lambda$, the identity holds for all $\lambda$.
\end{proof}

In particular, by~\eqref{eq:count}, for $\lambda>-1$ the number of distance eigenvalues of $G$
larger than $\lambda$ is $\ip(S_\lambda)-(h-1)$, for $\lambda<-2$ the number of distance eigenvalues
smaller than $\lambda$ is $\ip(S_\lambda)-(h+1)$, and in both cases the multiplicity of $\lambda$ is
$\iz(S_\lambda)$. This gives the positive definiteness arguments of~\cite{AAKS21} a precise
meaning: for $\lambda>-1$, the matrix $S_\lambda$ is positive definite if and only if exactly $h+1$
distance eigenvalues are larger than $\lambda$.

\begin{corollary}\label{cor:dualcount}
For all $\lambda\in\R$,
$\det(D-\lambda I)=(-1)^{h-1}(-\lambda-2)^{t-h}(-\lambda-1)^{s-h}\det S_\lambda$. In particular,
$\det D=(-1)^{n-h-1}\,2^{\,t-h}\det S_0$, where $S_0$ is the matrix~\eqref{eq:S} for $\lambda=0$,
with diagonal $(t_1-2,s_1,t_2,\dots,t_h,s_h-2)$ and off-diagonal entries $\sqrt2$.
\end{corollary}

\begin{proof}
Combine Theorem~\ref{thm:dual}(c) with Corollary~\ref{cor:det}.
\end{proof}

Corollary~\ref{cor:dualcount} should be compared with the determinant formulas
of~\cite[Section~5]{AAKS21}; it shows that $D$ is singular if and only if the last leading
principal minor of $S_0$, computed by the recurrence~\eqref{eq:jacobi}, vanishes.

\subsection{The eigenvalues \texorpdfstring{$\mu_{h+1}$ and $\mu_h$}{mu(h+1) and mu(h)}}

By Theorem~\ref{thm:known}, $\mu_{h+1}$ is the smallest distance eigenvalue larger than $-1$ if
$t_1\ge2$, and $\mu_{h+1}=-1$ if $t_1=1$. Since the first and the last diagonal entries of
$S_\lambda$ decrease with $\lambda$, Theorem~\ref{thm:dual} locates $\mu_{h+1}$ and $\mu_h$
in terms of $t_1$ and $s_h$ alone.

\begin{theorem}\label{thm:mu}
Let $G$ be a connected threshold graph with signature $(t_1,s_1,\dots,t_h,s_h)$ and distance
eigenvalues $\mu_1\ge\dots\ge\mu_n$.
\begin{enumerate}[label=\textup{(\alph*)},leftmargin=2.2em]
\item If $t_1\ge2$, then $-1<\mu_{h+1}<\min\{t_1-2,\ s_h/2-1\}$.
\item If $h\ge2$, then $\mu_h\le\max\{t_1-2,\ s_h/2-1\}$.
\end{enumerate}
The two upper bounds in \textup{(a)} are best possible: for the complete split graphs $G(0^t1^s)$
with $t\ge2$, one has $\mu_2\to t-2$ as $s\to\infty$ with $t$ fixed, and $\mu_2\to s/2-1$ as
$t\to\infty$ with $s$ fixed.
\end{theorem}

\begin{proof}
For $\lambda>-1$, Theorem~\ref{thm:dual}(a) and~\eqref{eq:count} show that the number of distance
eigenvalues that are at least $\lambda$ is
\begin{equation}\label{eq:atleast}
\#\{k:\mu_k\ge\lambda\}=\ip(S_\lambda)+\iz(S_\lambda)-(h-1)=h+1-\im(S_\lambda).
\end{equation}

(a) The lower bound is Theorem~\ref{thm:known}(b). Let $\lambda_1=\min\{t_1-2,s_h/2-1\}$; then
$\lambda_1\ge-\tfrac12$, because $t_1\ge2$ and $s_h\ge1$, and $\omega(\lambda_1)>0$. By the choice
of $\lambda_1$, the first or the last diagonal entry of $S_{\lambda_1}$ is zero. The principal
submatrix of order two of $S_{\lambda_1}$ that contains this entry and the adjacent index has
determinant $-\omega(\lambda_1)^2<0$, so it has a negative eigenvalue, and
$\im(S_{\lambda_1})\ge1$ by interlacing. By~\eqref{eq:atleast}, at most $h$ distance eigenvalues
are at least $\lambda_1$; hence $\mu_{h+1}<\lambda_1$.

(b) Let $\lambda>\lambda_2=\max\{t_1-2,s_h/2-1\}$; then $\lambda>-\tfrac12$, and the first and the
last diagonal entries of $S_\lambda$ are negative. As $h\ge2$, the indices $1$ and $2h$ are not
adjacent, so the principal submatrix of $S_\lambda$ on $\{1,2h\}$ is diagonal with two negative
entries, and $\im(S_\lambda)\ge2$ by interlacing. By~\eqref{eq:atleast}, at most $h-1$ distance
eigenvalues are at least $\lambda$, that is, $\mu_h<\lambda$. Letting $\lambda$ decrease to
$\lambda_2$ gives~(b).

For $G(0^t1^s)$ with $t\ge2$ we have $h=1$ and, by Theorem~\ref{thm:known} and
Corollary~\ref{cor:dualcount}, $\mu_1$ and $\mu_2$ are the roots of
\[
\det S_\lambda=(t-2-\lambda)(s-2-2\lambda)-(\lambda+1)(\lambda+2)=\lambda^2-P\lambda+Q,
\]
where $P=2t+s-3$ and $Q=(t-2)(s-2)-2$.
Thus $\mu_2=2Q/\bigl(P+\sqrt{P^2-4Q}\bigr)$, which tends to $t-2$ as $s\to\infty$ and to $(s-2)/2$
as $t\to\infty$, because $Q/P$ has these limits and $Q/P^2\to0$.
\end{proof}

\begin{corollary}\label{cor:half}
Let $G$ be a connected threshold graph with $t_1\ge2$ and $s_h=1$. Then $-1<\mu_{h+1}<-\tfrac12$.
In particular, every connected threshold graph for which $-1$ is not a distance eigenvalue has a
distance eigenvalue in the interval $(-1,-\tfrac12)$. The constant $-\tfrac12$ cannot be replaced
by a smaller one: for the star $K_{1,m}$, $m\ge2$,
\[
\mu_2=m-1-\sqrt{m^2-m+1}=-\frac12-\frac{3}{8m}+O(m^{-2}).
\]
\end{corollary}

\begin{proof}
The first statement is Theorem~\ref{thm:mu}(a), since $\min\{t_1-2,s_h/2-1\}=-\tfrac12$. The
second one follows from Corollary~\ref{cor:minus}(a). For the star, $(t,s)=(m,1)$ in the last part
of the proof of Theorem~\ref{thm:mu}, so $\mu_2$ is the smaller root of
$\lambda^2-2(m-1)\lambda-m$.
\end{proof}

Theorem~\ref{thm:mu}(a) complements~\cite[Theorem~3.1]{AAKS21}, which provides, for each
threshold graph, an interval containing no distance eigenvalues other than $-1$ and $-2$, and whose
right end point is the minimum of several quantities, among them $t_1-2$ and $s_h/2-1$; for
$t_1\ge2$ the eigenvalue $\mu_{h+1}$ lies to the left of both of them.

Corollary~\ref{cor:half} also answers the following question, which is opposite to the one
considered in~\cite{LHL18,AAKS21}: which intervals contain no distance eigenvalue of at least one
connected threshold graph?

\begin{corollary}\label{cor:intervals}
Let $\Omega\subseteq\R$ be a nonempty interval that is bounded above. There is a connected
threshold graph on at least two vertices with no distance eigenvalue in $\Omega$ if and only if
$-1\notin\Omega$, or $-2\notin\Omega$ and $\sup\Omega<-\tfrac12$.
\end{corollary}

\begin{proof}
The distance eigenvalues of $K_m$ are $m-1$ and $-1$; so if $-1\notin\Omega$, then $K_m$ has no
distance eigenvalue in $\Omega$ as soon as $m-1>\sup\Omega$. By Theorem~\ref{thm:known} and
Corollary~\ref{cor:half}, the distance eigenvalues of the star $K_{1,m}$, $m\ge2$, are $-2$, a
positive number, and a number in $(-1,-\tfrac12)$ that tends to $-\tfrac12$ as $m\to\infty$; so
if $-2\notin\Omega$ and $\sup\Omega<-\tfrac12$, then $K_{1,m}$ has no distance eigenvalue in
$\Omega$ for all large $m$. Conversely, let $G$ have no distance eigenvalue in $\Omega$, and
suppose that $-1\in\Omega$. By Corollary~\ref{cor:minus}, $t_1\ge2$, all $s_i$ equal $1$, and $-2$
is a distance eigenvalue of $G$, so $-2\notin\Omega$. By Corollary~\ref{cor:half},
$\mu_{h+1}\in(-1,-\tfrac12)$. Since $\Omega$ is an interval that contains $-1$ but not
$\mu_{h+1}$, we get $\sup\Omega\le\mu_{h+1}<-\tfrac12$.
\end{proof}

The hypothesis that $\Omega$ is bounded above cannot be dropped: the largest distance eigenvalue
of a connected graph on $n\ge2$ vertices is at least $n-1\ge1$, because its distance matrix
dominates entrywise that of $K_n$. Hence an interval that is not bounded above is free of distance
eigenvalues of some connected threshold graph if and only if it does not contain $1$, in which
case $K_2$ is an example.

\subsection{Upper bounds for the number of positive eigenvalues}

At $\lambda=0$, Theorem~\ref{thm:dual}(a) gives
\begin{equation}\label{eq:ipS0}
\ip(D)=\ip(S_0)-(h-1),\qquad \iz(D)=\iz(S_0),
\end{equation}
where $S_0=\mathcal J\bigl((t_1-2,s_1,t_2,s_2,\dots,t_h,s_h-2);(\sqrt2,\dots,\sqrt2)\bigr)$.

\begin{proposition}\label{prop:upper}
Let $G$ be a connected threshold graph with signature $(t_1,s_1,\dots,t_h,s_h)$.
\begin{enumerate}[label=\textup{(\alph*)},leftmargin=2.2em]
\item The number of positive distance eigenvalues satisfies $\ip(D)\le h+1$, with equality if and
only if $S_0$ is positive definite.
\item If $t_1\ge4$, $s_h\ge4$ and all the other entries of the signature are at least $3$, then
$\In(D)=(h+1,0,n-h-1)$. Conversely, $\ip(D)=h+1$ implies $t_1\ge3$ and $s_h\ge3$.
\item If $t_1\le2$ or $s_h\le2$, then $\ip(D)\le h$.
\item If $h\ge2$, $t_1\le2$ and $s_h\le2$, then $\ip(D)\le h-1$.
\end{enumerate}
\end{proposition}

The bound in~(a) also follows at once from Theorem~\ref{thm:known}(b); the point of~(a) is the
characterization of equality.

\begin{proof}
Part~(a) follows from~\eqref{eq:ipS0}, since $\ip(S_0)\le 2h$ with equality if and only if $S_0$ is
positive definite. (b) Under the stated hypotheses, $S_0$ has positive diagonal and is strictly
diagonally dominant: its first and last diagonal entries are at least $2>\sqrt2$, and the others
are at least $3>2\sqrt2$. By Gershgorin's theorem, $S_0$ is positive definite, and
$\In(D)=(h+1,0,n-h-1)$ by~\eqref{eq:ipS0}. Conversely, a positive definite matrix has positive diagonal entries. (c) If
$t_1=1$, only $h$ distance eigenvalues are larger than $-1$, by Theorem~\ref{thm:known}(b). If
$t_1\ge2$, then $\mu_{h+1}<\min\{t_1-2,s_h/2-1\}\le0$ by Theorem~\ref{thm:mu}(a). (d) By
Theorem~\ref{thm:mu}(b), $\mu_h\le\max\{t_1-2,s_h/2-1\}\le0$.
\end{proof}

Since $S_0$ depends on the signature only through its diagonal, reversing the signature reverses
$S_0$. This gives a symmetry of the inertia that is not visible in the spectrum.

\begin{corollary}\label{cor:reversal}
Let $G$ and $G'$ be the connected threshold graphs with signatures $(t_1,s_1,\dots,t_h,s_h)$ and
$(s_h,t_h,\dots,s_1,t_1)$. Then $\In(D(G))=\In(D(G'))$.
\end{corollary}

\begin{proof}
The graphs $G$ and $G'$ have the same order and the same number of levels, and the dual matrix
$S_0$ of $G'$, whose diagonal is $(s_h-2,t_h,\dots,s_1,t_1-2)$, is obtained from that of $G$ by
reversing the order of its rows and columns. Hence the two matrices $S_0$ have the same inertia,
and~\eqref{eq:ipS0} gives $\ip(D(G))=\ip(D(G'))$ and $\iz(D(G))=\iz(D(G'))$.
\end{proof}

The two spectra differ in general: the path $G(0^21)$ on three vertices has distance eigenvalues
$1\pm\sqrt3$ and $-2$, whereas the triangle $G(0\,1^2)$, obtained by reversing the signature
$(2,1)$, has $2$, $-1$ and $-1$; both inertias are $(1,0,2)$.

\begin{proof}[Proof of Theorem~\ref{thm:main}\textup{(c)}]
Combine Proposition~\ref{prop:upper}(a) with the first assertion of
Proposition~\ref{prop:upper}(b).
\end{proof}

For the running example $G_0$ we have $t_1=s_h=2$. Theorem~\ref{thm:mu} gives $-1<\mu_3<0$ and
$\mu_2\le0$, and Proposition~\ref{prop:upper}(d) gives $\ip(D(G_0))\le1$; by
Example~\ref{ex:running}, $\mu_3=-0.716$, $\mu_2=-0.351$ and $\ip(D(G_0))=1$.

\begin{example}[One level]\label{ex:split}
For the complete split graph $G(0^t1^s)$, $n=t+s$, we have
$S_0=\bigl[\begin{smallmatrix}t-2&\sqrt2\\ \sqrt2&s-2\end{smallmatrix}\bigr]$ and
$\det S_0=(t-2)(s-2)-2$. If $(t-2)(s-2)>2$, then $t,s\ge3$ and $S_0$ is positive definite; if
$(t-2)(s-2)=2$, that is, $(t,s)\in\{(3,4),(4,3)\}$, then $\In(S_0)=(1,1,0)$; and if
$(t-2)(s-2)<2$, then $\In(S_0)=(1,0,1)$. By~\eqref{eq:ipS0} and Theorem~\ref{thm:dual}(a),
\[
\In(D)=\begin{cases}(2,0,n-2)&\text{if }(t-2)(s-2)>2,\\ (1,1,n-2)&\text{if }(t-2)(s-2)=2,\\
(1,0,n-1)&\text{if }(t-2)(s-2)<2.\end{cases}
\]
\end{example}

\begin{example}[Two periodic families]\label{ex:families}
Let $k\ge1$. (a) For $G=G\bigl((0^41^4)^k\bigr)$ the diagonal of $S_0$ is $(2,4,4,\dots,4,2)$, so
Proposition~\ref{prop:upper}(b) applies: $\In(D)=(k+1,0,7k-1)$, and $\ip(D)=h+1$.

(b) For $G=G\bigl((0^31^3)^{k-1}0^31^5\bigr)$ the diagonal of $S_0$ is $(1,3,3,\dots,3)$. By
Lemma~\ref{lem:sweep}(i), the pivots of $S_0$ satisfy $d_1=1$ and $d_{j+1}=3-2/d_j$, so they are
all equal to $1$. Hence $S_0$ is positive definite and $\In(D)=(k+1,0,5k+1)$: here $n=6k+2$ and
$\ip(D)=h+1=(n+4)/6$.
\end{example}

\section{Proof of Theorem~\ref{thm:main}(a) and (b)}\label{sec:positive}

In this section we prove the two bounds on the number of positive distance eigenvalues. For
convenience, we restate the corresponding parts of Theorem~\ref{thm:main}, with $a(h)$ as
in~\eqref{eq:ah}.

\begin{trivlist}\item[]\textbf{Theorem~\ref{thm:main}(a),(b).}\ \itshape
The distance matrix of the antiregular graph $A_{2h}$ is nonsingular and has exactly $a(h)$
positive eigenvalues, and every connected threshold graph $G$ with $h$ levels satisfies
$a(h)\le\ip(D(G))\le h+1$.
\end{trivlist}

The upper bound is part of Theorem~\ref{thm:known}(b). The lower bound reduces to the antiregular
graph by interlacing.

\begin{lemma}\label{lem:monotone}
Let $H$ be a connected induced subgraph, with at least two vertices, of a connected threshold
graph $G$. Then $\mu_k(D(G))\ge\mu_k(D(H))$ for $1\le k\le|V(H)|$, and in particular
$\ip(D(G))\ge\ip(D(H))$. Consequently, if $G$ has $h$ levels, then
$\ip(D(G))\ge\ip(D(A_{2h}))$.
\end{lemma}

\begin{proof}
By Lemma~\ref{lem:induced}, $D(H)$ is a principal submatrix of $D(G)$, and the inequalities follow
from Lemma~\ref{lem:tools}(c). For the last assertion, choose one vertex in each cell of $G$; by
Lemma~\ref{lem:induced} these $2h$ vertices induce $A_{2h}$.
\end{proof}

It remains to determine the inertia of $D(A_{2h})$, which we do in the following slightly more
precise form of Theorem~\ref{thm:main}(a).

\begin{theorem}\label{thm:antiregular}
For every $h\ge1$, the inertia of the distance matrix of the antiregular graph $A_{2h}$ is
$\bigl(a(h),\,0,\,2h-a(h)\bigr)$, where $a(h)$ is given by~\eqref{eq:ah}.
\end{theorem}

\emph{Proof sketch.} By~\eqref{eq:ipS0}, it suffices to count the negative eigenvalues of the dual
matrix $S_0$, which for $A_{2h}$ is $I+\sqrt2\,A(P_{2h})$ with its two corner entries decreased
by~$2$. Its leading principal minors of order less than $2h$ satisfy a linear recurrence with
characteristic roots $\sqrt2\,e^{\pm i\psi}$, $\cos\psi=1/(2\sqrt2)$, so they have the closed form
of Step~1. The irrationality of $\theta/\pi$ shows that no minor vanishes (Steps~2 and~4), so the
number of negative eigenvalues is the number of sign changes of the minors. The changes up to order
$2h-1$ are counted by the zeros of a cosine (Step~3), and the last one by comparing two tangents
(Step~4); Step~5 assembles the count.

\begin{proof}
All cells of $A_{2h}$ are singletons. Hence $S_0$ is here the tridiagonal matrix of order $2h$
with diagonal $(-1,1,\dots,1,-1)$ and off-diagonal entries $\sqrt2$; for $h=1$ its diagonal is
$(-1,-1)$.
By~\eqref{eq:ipS0} it suffices to show that $S_0$ is nonsingular and that
$\im(S_0)=h+1-a(h)$. Let
$q_k$ be the leading principal minor of order $k$ of $S_0$, with $q_0=1$. Expanding along the last
row,
\begin{equation}\label{eq:qrec}
q_1=-1,\qquad q_k=q_{k-1}-2q_{k-2}\ \ (2\le k\le 2h-1),\qquad q_{2h}=-q_{2h-1}-2q_{2h-2}.
\end{equation}

\emph{Step 1: a closed form.} Let $\psi=(\pi-\theta)/2$ and $\varphi=\pi/2-\theta$. Then
$\cos2\psi=-\tfrac34$, so $\cos\psi=\tfrac{1}{2\sqrt2}$ and $\sin\psi=\tfrac{\sqrt7}{2\sqrt2}$, while
$\cos\varphi=\tfrac{\sqrt7}{4}$ and $\sin\varphi=\tfrac34$. We claim that
\begin{equation}\label{eq:qclosed}
q_k=\frac{4}{\sqrt7}\,2^{k/2}\cos(k\psi+\varphi)\qquad(0\le k\le 2h-1).
\end{equation}
Indeed, denote the right-hand side by $x_k$. Since
\[
\cos(k\psi+\varphi)+\cos((k-2)\psi+\varphi)=2\cos\psi\cos((k-1)\psi+\varphi),
\]
we have $x_k=2\sqrt2\cos\psi\,x_{k-1}-2x_{k-2}=x_{k-1}-2x_{k-2}$. Moreover
$x_0=\tfrac{4}{\sqrt7}\cos\varphi=1$ and
\[
x_1=\frac{4\sqrt2}{\sqrt7}\,(\cos\psi\cos\varphi-\sin\psi\sin\varphi)
=\frac{4\sqrt2}{\sqrt7}\Bigl(\frac{\sqrt7}{8\sqrt2}-\frac{3\sqrt7}{8\sqrt2}\Bigr)=-1 .
\]

\emph{Step 2: no minor vanishes.} The number $\theta/\pi$ is irrational: if $\theta$ were a
rational multiple of $\pi$, then the rational number $\cos\theta=\tfrac34$ would belong to
$\{0,\pm\tfrac12,\pm1\}$ by Niven's theorem~\cite[Corollary~3.12]{Niv56}. Put
$\xi_k=k\psi+\varphi=\tfrac12\bigl((k+1)\pi-(k+2)\theta\bigr)$. If $\cos\xi_k=0$ for some $k\ge0$,
then $(k+1)\pi-(k+2)\theta$ is an odd multiple of $\pi$, so $(k+2)\theta\in\pi\Z$, which is
impossible. Hence $q_k\ne0$ for $0\le k\le 2h-1$.

\emph{Step 3: sign changes up to $q_{2h-1}$.} The sequence $\xi_k$ increases in steps of
$\psi\in(0,\tfrac\pi2)$, starting from $\xi_0=\varphi\in(0,\tfrac\pi2)$. For $1\le k\le 2h-1$, the
numbers $q_{k-1}$ and $q_k$ have opposite signs if and only if the interval $(\xi_{k-1},\xi_k)$,
whose length is less than $\pi$, contains a zero of the cosine, that is, a point of
$\tfrac\pi2+\pi\Z$. Therefore the number $\nu$ of indices $k\in\{1,\dots,2h-1\}$ with
$q_{k-1}q_k<0$ equals the number of integers $j\ge0$ with $\tfrac\pi2+j\pi<\xi_{2h-1}$, that is,
$\nu=\lfloor\xi_{2h-1}/\pi+\tfrac12\rfloor$. Writing
\[
y=\frac{(2h+1)\,\theta}{2\pi},\qquad\text{so that}\qquad \xi_{2h-1}=h\pi-\pi y,
\]
we obtain $\nu=\lfloor h+\tfrac12-y\rfloor$.

\emph{Step 4: the last minor.} By~\eqref{eq:qrec} and~\eqref{eq:qclosed}, with $\xi=\xi_{2h-1}$,
\begin{align*}
\frac{q_{2h}}{q_{2h-1}}&=-1-\sqrt2\,\frac{\cos(\xi-\psi)}{\cos\xi}
=-1-\sqrt2\,(\cos\psi+\sin\psi\tan\xi)\\
&=-\frac32-\frac{\sqrt7}{2}\tan\xi
=\frac{\sqrt7}{2}\bigl(\tan\pi y-\tan\varphi\bigr),
\end{align*}
because $\tan\xi=-\tan\pi y$ and $\tan\varphi=3/\sqrt7$. If $q_{2h}=0$, then
$\pi y-\varphi\in\pi\Z$, that is, $(2h+3)\theta\in\pi+2\pi\Z$, which is again impossible. Hence
$q_{2h}\ne0$ and $S_0$ is nonsingular. Let $f=y-\lfloor y\rfloor$; then $f\in(0,1)$ and
$f\ne\tfrac12$, since $\cos\xi\ne0$. As $\varphi/\pi=\tfrac12-\theta/\pi\in(0,\tfrac12)$, we have
$\tan\pi y=\tan\pi f<\tan\varphi$ if and only if $f<\tfrac12-\theta/\pi$ or $f>\tfrac12$.

\emph{Step 5: conclusion.} Since all the leading principal minors of $S_0$ are nonzero,
$\im(S_0)$ is the number of sign changes in $1,q_1,\dots,q_{2h}$, see~\eqref{eq:jacobi}; hence
\[
\im(S_0)=\nu+\bigl[\,f<\tfrac12-\tfrac\theta\pi\ \text{ or }\ f>\tfrac12\,\bigr],
\]
where $[\,\cdot\,]$ equals $1$ if the statement inside is true and $0$ otherwise, and
$\nu=h-\lfloor y\rfloor+\lfloor\tfrac12-f\rfloor=h-\lfloor y\rfloor-[\,f>\tfrac12\,]$. By~\eqref{eq:ipS0},
\[
\ip\bigl(D(A_{2h})\bigr)=2h-\im(S_0)-(h-1)
=\lfloor y\rfloor+1-\bigl[\,f<\tfrac12-\tfrac\theta\pi\,\bigr]
=\lfloor y\rfloor+\bigl[\,f>\tfrac12-\tfrac\theta\pi\,\bigr],
\]
where the last equality uses $f\ne\tfrac12-\theta/\pi$, which holds because $q_{2h}\ne0$. Since
$0<\tfrac12+\theta/\pi<1$, the last expression equals
$\lfloor y+\tfrac12+\theta/\pi\rfloor=\lfloor(2h+3)\theta/(2\pi)+\tfrac12\rfloor$. Finally,
$\iz(D(A_{2h}))=\iz(S_0)=0$.
\end{proof}

\begin{remark}\label{rem:antiregular}
(i) One has $\theta/\pi=0.23005\ldots$, and $a(h)=1,2,3,4$ for $1\le h\le5$, $6\le h\le9$,
$10\le h\le13$ and $14\le h\le18$, respectively.

(ii) By~\eqref{eq:dist}, $D=2J-(A+2I)$, so $\ip(D)$ exceeds the number of adjacency eigenvalues
of $G$ smaller than $-2$ by $0$ or $1$. For $G=A_{2h}$, the localization of the adjacency
eigenvalues in~\cite[Theorem~5.2]{ALPS18} then yields $a(h)=h\theta/\pi+O(1)$.
Theorem~\ref{thm:antiregular} gives the exact value.
\end{remark}

\begin{proof}[Proof of Theorem~\ref{thm:main}\textup{(a)} and \textup{(b)}]
Part~(a) is Theorem~\ref{thm:antiregular}. In~(b), the lower bound follows from
Lemma~\ref{lem:monotone} and Theorem~\ref{thm:antiregular}, and the upper bound from
Theorem~\ref{thm:known}(b), or from Proposition~\ref{prop:upper}(a).
\end{proof}

Since $\theta/\pi>0.23$, Theorem~\ref{thm:main}(b) gives $\ip(D(G))>0.23\,h-0.16$ for every
connected threshold graph $G$ with $h$ levels.

\begin{corollary}\label{cor:one}
Let $G$ be a connected threshold graph with $h$ levels such that $\ip(D(G))=1$. Then $h\le5$.
Moreover, if $h=5$, then $G$ is the antiregular graph $A_{10}$, and if $h=1$, then
$G=G(0^t1^s)$ with $(t-2)(s-2)\le2$.
\end{corollary}

\begin{proof}
Since $a$ is nondecreasing and $a(6)=2$, Theorem~\ref{thm:main}(b) gives $\ip(D(G))\ge2$ whenever
$h\ge6$. The case $h=1$ is
Example~\ref{ex:split}. Let now $h=5$ and $G\ne A_{10}$. Then some entry of the signature of $G$,
say the $p$-th, is at least $2$, and by Lemma~\ref{lem:induced} the graph $G$ contains as an induced
subgraph the threshold graph $A_{10}^{(p)}$ whose signature has $p$-th entry $2$ and all other
entries $1$. By Lemma~\ref{lem:monotone} it suffices to show that $\ip(D(A_{10}^{(p)}))=2$ for
$1\le p\le10$. The matrix $S_0$ of $A_{10}^{(p)}$ is
$\mathcal J\bigl((-1,1,1,1,1,1,1,1,1,-1)+e_p^{\T};(\sqrt2,\dots,\sqrt2)\bigr)$. By
Corollary~\ref{cor:reversal}, the graphs $A_{10}^{(p)}$ and $A_{10}^{(11-p)}$ have the same
inertia, so we may assume $6\le p\le10$. Table~\ref{tab:minors} lists the leading principal minors $q_1,\dots,q_{10}$ of
these five matrices, computed from $q_k=a_kq_{k-1}-2q_{k-2}$. None of them vanishes, and in each
row the sequence $1,q_1,\dots,q_{10}$ has exactly four sign changes. By~\eqref{eq:jacobi},
$\im(S_0)=4$ and $\ip(S_0)=6$, and~\eqref{eq:ipS0} gives $\ip(D(A_{10}^{(p)}))=6-4=2$.
\end{proof}

\begin{table}[ht]
\centering
\begin{tabular}{crrrrrrrrrr}
\toprule
$p$ & $q_1$ & $q_2$ & $q_3$ & $q_4$ & $q_5$ & $q_6$ & $q_7$ & $q_8$ & $q_9$ & $q_{10}$\\
\midrule
$6$  & $-1$ & $-3$ & $-1$ & $5$ & $7$ & $4$  & $-10$ & $-18$ & $2$  & $34$\\
$7$  & $-1$ & $-3$ & $-1$ & $5$ & $7$ & $-3$ & $-20$ & $-14$ & $26$ & $2$\\
$8$  & $-1$ & $-3$ & $-1$ & $5$ & $7$ & $-3$ & $-17$ & $-28$ & $6$  & $50$\\
$9$  & $-1$ & $-3$ & $-1$ & $5$ & $7$ & $-3$ & $-17$ & $-11$ & $12$ & $10$\\
$10$ & $-1$ & $-3$ & $-1$ & $5$ & $7$ & $-3$ & $-17$ & $-11$ & $23$ & $22$\\
\midrule
$A_{10}$ & $-1$ & $-3$ & $-1$ & $5$ & $7$ & $-3$ & $-17$ & $-11$ & $23$ & $-1$\\
\bottomrule
\end{tabular}
\caption{Leading principal minors of $S_0$ for the graphs $A_{10}^{(p)}$, $6\le p\le10$, used in
the proof of Corollary~\ref{cor:one}. The last row, for $A_{10}$ itself, has five sign changes, in
accordance with $a(5)=1$.}
\label{tab:minors}
\end{table}

\section{Concluding remarks and open problems}\label{sec:final}

We have shown that the number of positive distance eigenvalues of a connected threshold graph with
$h$ levels lies between $a(h)$, the integer nearest to $(h+\frac32)\arccos(\frac34)/\pi$, and
$h+1$, and that
\begin{enumerate}[label=\textup{(\alph*)},leftmargin=2.2em]
\item the lower bound is attained by the antiregular graph $A_{2h}$, whose distance matrix is
nonsingular, and, for instance, by $G(0^2\,1\,0\,1^2)$ when $h=2$;
\item the upper bound is attained exactly when the dual matrix $S_0$, a tridiagonal matrix whose
diagonal is the signature corrected at both ends, is positive definite.
\end{enumerate}
The tool is the reduced pencil $T(\lambda)$, a tridiagonal matrix of order $2h$, linear in
$\lambda$, to which $D-\lambda I$ is congruent up to a scalar part.

\paragraph{Where the method stops.}
Step~1 of the proof of Theorem~\ref{thm:reduction} applies to every class of twins in any connected
graph. Step~2 relies on more: an ordering of the vertices in which the distance from each vertex
to all earlier vertices is constant. For a graph of diameter two this means that each vertex is
adjacent to all or to none of the earlier vertices, so such an ordering exists only for threshold
graphs; in particular, the reduced pencil has no direct analogue for cographs that are not
threshold graphs, although the algorithm of~\cite{Du18} still computes their distance inertia
vertex by vertex (see~\cite{JTT18} for the adjacency matrix). For a chain graph, whose distance matrix takes the values $1$, $2$ and $3$ and which was
treated together with threshold graphs in~\cite{AAKS21}, no such ordering exists either, unless
the graph is a star: the last vertex is at distance $2$ from the other vertices of its color class
and at odd distance from the vertices of the other class. Within threshold graphs, on the other hand, Step~2 uses only that the
entries of the matrix depend on the later vertex, and this gives the following extension.

\begin{remark}[Other matrices]\label{rem:other}
For real numbers $a,b$ let $M_{a,b}=a\,(J-I-A)+b\,A$, so that $D=M_{2,1}$, the adjacency matrix is
$M_{0,1}$ and the Seidel matrix is $M_{1,-1}$. The proof of Theorem~\ref{thm:reduction} gives
verbatim, for a connected threshold graph,
\[
M_{a,b}-\lambda I\ \cong\ \bigl(-(\lambda+a)\,I_{t-h}\bigr)\oplus\bigl(-(\lambda+b)\,I_{s-h}\bigr)\oplus
\bigl(\Sigma_{a,b}-E\,\Gamma_{a,b}(\lambda)\,E^{\T}\bigr),
\]
where $\Sigma_{a,b}=\diag(a-b,\,b-a,\dots,a-b,\,b-a,\,a-b,\,b)$ and
$\Gamma_{a,b}(\lambda)=\diag\bigl(\tfrac{\lambda+a}{t_1},\tfrac{\lambda+b}{s_1},\dots,
\tfrac{\lambda+a}{t_h},\tfrac{\lambda+b}{s_h}\bigr)$. Hence Algorithm~\ref{alg:inertia}, with these
data, computes the inertia of every matrix in the linear span of $A$, $J$ and $I$ with $O(h)$
operations; for $(a,b)=(0,1)$ this is a version of the algorithm of~\cite{JTT13a} whose cost does
not depend on $n$. The matrices $M_{a,b}-\lambda I$ are exactly the matrices obtained from $D$ by
replacing its entries $0$, $1$ and $2$ by real parameters, the family studied in~\cite{JMS25}. We
have not explored the consequences of the reduction for matrices other than $D$.
\end{remark}

\paragraph{Graphs with one positive distance eigenvalue.}
By Corollary~\ref{cor:one}, a connected threshold graph with $\ip(D)=1$ has $h\le5$; for $h=1$ these
are the graphs $G(0^t1^s)$ with $(t-2)(s-2)\le2$, and for $h=5$ only $A_{10}$. For each $h$, the set
of signatures with $\ip(D)\ge2$ is closed under increasing the entries, by
Lemmas~\ref{lem:induced} and~\ref{lem:monotone}, and by Dickson's lemma it therefore consists of
the signatures that dominate entrywise one of finitely many minimal ones. The open cases $2\le h\le4$
are thus finite problems.

\begin{problem}\label{prob:one}
For $h\in\{2,3,4\}$, determine the minimal signatures $(t_1,s_1,\dots,t_h,s_h)$ with $\ip(D)\ge2$.
\end{problem}

For $h=2$ we computed, with Algorithm~\ref{alg:inertia}, all signatures with entries at most $22$
and found $15$ minimal ones, none with an entry larger than $9$. This suggests the following
answer, whose ``if'' part holds because each of the $15$ graphs listed has $\ip(D)\ge2$; the list is
invariant under the reversal of Corollary~\ref{cor:reversal}.

\begin{conjecture}\label{conj:h2}
A connected threshold graph with two levels has at least two positive distance eigenvalues if and
only if its signature dominates entrywise one of
\[
\begin{array}{lllll}
(1,1,1,9), & (1,1,2,4), & (1,1,3,3), & (1,2,1,7), & (1,3,1,6),\\
(1,5,1,5), & (2,1,1,5), & (3,1,1,3), & (3,3,1,1), & (4,2,1,1),\\
(5,1,1,2), & (5,1,5,1), & (6,1,3,1), & (7,1,2,1), & (9,1,1,1).
\end{array}
\]
\end{conjecture}

For $h=3$ and $h=4$ the same computation, with entries at most $9$ and $5$, respectively, finds
minimal signatures with entries equal to the bound, so it is inconclusive.

\paragraph{The maximum number of positive eigenvalues.}
Theorem~\ref{thm:main}(c) describes the graphs with $h+1$ positive distance eigenvalues, but it
does not bound $\ip(D)$ in terms of the order. Example~\ref{ex:families}(b) gives graphs on
$n=6k+2$ vertices with $(n+4)/6$ positive distance eigenvalues.

\begin{problem}\label{prob:max}
Is it true that $\ip(D(G))\le\lfloor(n+4)/6\rfloor$ for every connected threshold graph $G$ on $n$
vertices?
\end{problem}

An exhaustive computation with Algorithm~\ref{alg:inertia} shows that, for every $n\le18$, the
maximum of $\ip(D(G))$ over the $2^{n-2}$ connected threshold graphs on $n$ vertices is exactly
$\lfloor(n+4)/6\rfloor$.

\section*{Acknowledgments}
This study was financed in part by the Coordena\c{c}\~ao de Aperfei\c{c}oamento de Pessoal de
N\'ivel Superior -- Brasil (CAPES) -- Finance Code 001. D.R.~Schmidt was supported by a postdoctoral
fellowship at the Universidade Federal de Santa Maria, funded by CAPES through the Programa de
Redu\c{c}\~ao de Assimetrias na P\'os-Gradua\c{c}\~ao (PRAPG), Edital no.~14/2023, process
no.~88887.909685/2023-00.

\section*{Declaration of competing interest}
The authors declare that they have no known competing financial interests or personal relationships
that could have appeared to influence the work reported in this paper.

\section*{Data availability}
The code used for the computer verification described in Remark~\ref{rem:computer} is available
from the corresponding author upon reasonable request.

\section*{Declaration of generative AI and AI-assisted technologies in the writing process}
During the preparation of this work D.R.~Schmidt used Claude (Anthropic) to explore the results, to
write the verification code. After using this tool, the authors
reviewed and edited the content as needed and take full responsibility for the content of the
published article.

\end{document}